\documentclass[11pt]{article}
\usepackage[a4paper,margin=25mm]{geometry}
\usepackage[T1]{fontenc}
\usepackage{lmodern,microtype,amsmath,amssymb,amsthm,mathtools,bm}
\usepackage{xcolor,enumitem,booktabs,needspace,multicol}
\usepackage[colorlinks=true,linkcolor=blue!50!black,citecolor=blue!50!black,urlcolor=blue!50!black]{hyperref}
\hypersetup{
  bookmarksdepth=2,
  pdftitle={Why Does the Weil--Petersson Norm Arise from SLE Loops?},
  pdfauthor={Chunhao Cai},
  pdfkeywords={Schramm--Loewner evolution, SLE loop measures, Malliavin calculus,
               Schwarzian derivative, conformal welding, Weil--Petersson norm}
}
\setlist{itemsep=3pt,topsep=5pt}
\allowdisplaybreaks[2]
\numberwithin{equation}{section}
\newtheorem{theorem}{Theorem}[section]
\newtheorem{lemma}[theorem]{Lemma}
\newtheorem{proposition}[theorem]{Proposition}

\title{Why Does the Weil--Petersson Norm Arise from SLE Loops?}
\author{Chunhao Cai\\[3pt]
  \small School of Mathematics (Zhuhai), Sun Yat-Sen University, China\\
  \small\href{mailto:caichh9@mail.sysu.edu.cn}{\nolinkurl{caichh9@mail.sysu.edu.cn}}}
\date{}
\makeatletter
\renewcommand{\@maketitle}{%
  \begin{center}
    {\LARGE \@title\par}
    \vspace{9pt}
    {\large\begin{tabular}[t]{c}\@author\end{tabular}\par}
  \end{center}}
\makeatother
\begin{document}
\maketitle
\begin{abstract}
For $0<\kappa\le4$ we differentiate the exterior conformal map of an
SLE$_\kappa$ loop in its reverse Brownian driving coordinate and obtain
a nonzero Dirichlet form on unrooted loops. At the circle, a variation
$(\dot b_{n-1})_{n\ge2}$ of the negative Laurent coefficients is
attainable exactly when $\sum_{n\ge2}(n^3-n)|\dot b_{n-1}|^2$ is finite.
The control is unique and its squared $L^2$ norm is $4/\kappa$ times
this sum. For polynomials in these modes the drift variation along the
circular arcs recovers the control up to a constant. For every bounded
Jordan loop, the same weights arise in the mixed variation of the
Schwarzian action. In both calculations the Weil--Petersson norm is
identified from the resulting Fourier coefficients.

\end{abstract}

\begingroup
\makeatletter
\setlength{\columnsep}{1.8em}
\setlength{\multicolsep}{6pt}
\renewcommand*\l@section[2]{%
  \addpenalty{-300}\addvspace{6pt plus 4pt}%
  \begingroup\hypersetup{linkcolor=blue!35!black}\bfseries\@dottedtocline{1}{0em}{1.6em}{#1}{#2}\endgroup
  \nobreak}
\renewcommand*\l@subsection[2]{%
  \nobreak\vskip 1pt plus 1.3pt\relax\@dottedtocline{2}{.65em}{2.3em}{#1}{#2}}
\renewcommand{\@dotsep}{5.5}
\renewcommand{\@pnumwidth}{1.35em}
\renewcommand{\@tocrmarg}{1.9em plus 3em}
\hyphenpenalty=10000
\hypersetup{linkcolor=black,linktoc=all}
\let\TOCref\ref
\renewcommand{\ref}[1]{\TOCref*{#1}}
\begin{center}\large\bfseries\contentsname\end{center}
\begin{multicols}{2}
\fontsize{10}{12.6}\selectfont
\raggedcolumns
\@starttoc{toc}
\end{multicols}
\makeatother
\endgroup
\clearpage

\section{Introduction}\label{route:sec}

Schramm--Loewner evolution (SLE) encodes a random curve by a Brownian
driving function \cite{Schramm}. What is the Cameron--Martin cost of
an infinitesimal change in the exterior map of a loop? For
$0<\kappa\le4$ we construct the Brownian differential on SLE$_\kappa$
loops. At the circle we linearize the driving equations and recover the
control from the exterior coefficients. Which of the resulting weights
persist in the conformal change of law away from the circle?

\subsection{Malliavin calculus on SLE loops}

Write $\widehat{\mathbb C}$ for the Riemann sphere and $\mathbb D$
for the unit disk. Put $S^1=\partial\mathbb D$ and
$\mathbb D^*=\widehat{\mathbb C}\setminus\overline{\mathbb D}$.
For a bounded Jordan loop $\Gamma$, let $K_\Gamma$ be the closure of its
bounded complementary component. Its normalized exterior map is
\begin{equation}\label{intro:exterior-map}
 f_\Gamma:\mathbb D^*\longrightarrow\widehat{\mathbb C}\setminus K_\Gamma,
 \qquad f_\Gamma(z)=cz+b_0+\sum_{n\ge1}b_nz^{-n},\quad c>0 .
\end{equation}
Put $g_\Gamma=f_\Gamma^{-1}$, $c=\operatorname{cap}K_\Gamma$ and
$\ell=\log c$. On the space $\mathcal J$ of bounded unoriented Jordan
loops use $\mathcal B_{\mathcal J}=\sigma(\ell,b_0,b_1/c,b_2/c,\ldots)$.
Let $\mu_a^1$ and $\mu$ denote the rooted and unrooted SLE$_\kappa$
trace measures of Section~\ref{pre:section}, with root $a\in\mathbb C$.

On $\Omega_B=\{\omega\in C([0,\infty),\mathbb R):\omega(0)=0\}$ let $B$ be
the coordinate process, $\mathcal F_B=\sigma(B_s:s\ge0)$ and $\mathbb P$
Wiener measure. Take $\Theta$ uniform on $[0,2\pi)$ and $\eta$ uniform
on $\{0,2\pi\}$, with $B,\Theta,\eta$ independent. If $t$ is log capacity
along the loop, reverse time is $s=\ell-t$. The entrance process $Y$,
driving angle $\Lambda$ and exterior flow $Z$ satisfy
\begin{align}
 dY_s&=\sqrt\kappa\,dB_s+2\cot(Y_s/2)\,ds,
       &Y_0&=\eta,\label{src:entrance-sde}\\
 \Lambda_s&=\Theta+\tfrac32(Y_s-\eta)-\tfrac{\sqrt\kappa}{2}B_s,
       &\xi_s&=e^{i\Lambda_s},\label{src:reverse-driver}\\
 \dot Z_s(z)&=Z_s(z)+\frac{2\xi_s Z_s(z)}{Z_s(z)-\xi_s},
       &Z_0(z)&=z,\quad 1<|z|<\infty.\label{src:reverse-ode}
\end{align}
Almost surely $0<Y_s<2\pi$ for all $s>0$. Put $F^s=e^{-s}Z_s$.
Locally uniformly for $1<|z|<\infty$,
\[
 F_*(z)=\lim_{s\to\infty}F^s(z)=z+c_0+\sum_{n\ge1}c_nz^{-n}.
\]
The loop
$\Phi=\Phi(a,\ell,\Theta,\eta,B)$ has exterior map $f_\Phi=a+e^\ell F_*$
whenever the omitted hull has Jordan boundary.

Put $d=1+\kappa/8$, $\alpha=2-d$ and $M_\kappa=\mu_0^1\{\ell>0\}$.
Let $M_\Gamma$ be the $d$-dimensional Minkowski content measure
and $L(\Gamma)=M_\Gamma(\Gamma)$ the natural length where defined.
With $dA$ planar area and $\delta_x$ unit mass at $x$, define on
$\Omega=\mathbb C\times\mathbb R\times[0,2\pi)\times\{0,2\pi\}\times\Omega_B$
\begin{equation}\label{src:product-source}
 Q_0=M_\kappa\alpha e^{-\alpha\ell}\,dA(a)\,d\ell\,
       \frac{d\Theta}{2\pi}\,\frac{\delta_0+\delta_{2\pi}}2(d\eta)\,\mathbb P(dB),
 \qquad Q=L(\Phi)^{-1}Q_0 .
\end{equation}
Proposition~\ref{src:prop:source} gives $\Phi\in\mathcal J$ and
$0<L(\Phi)<\infty$ $Q_0$-almost everywhere, with
$(a,\Phi)_*Q_0=dA(a)\,\mu_a^1(d\Gamma)$ and $\Phi_*Q=\mu$.

Write $H=L^2(0,\infty;\mathbb R)$, $D$ for the Malliavin derivative
in $B$, and $\mathbb D^{1,p}$ for its Wiener Sobolev space
\cite[Sections~1.2--1.3]{Nualart}. For a complex variable $X$ we use
$\|DX\|_H^2=\|D\operatorname{Re}X\|_H^2+\|D\operatorname{Im}X\|_H^2$.
For $\sigma>0$ our Fourier convention is
\[
 g(\theta)=\sum_{n\in\mathbb Z}\widehat g(n)e^{in\theta},\qquad
 \|g\|_{H^{-\sigma}(S^1)}^2
 =\sum_{n\in\mathbb Z}(1+|n|)^{-2\sigma}|\widehat g(n)|^2 .
\]
We read $F_*(e^{i\theta})-e^{i\theta}$ as $\sum_{n\ge0}c_ne^{-in\theta}$.

For real functions of the unrooted loop put $\Phi^*F=F\circ\Phi$.
On smooth bounded Wiener cylinders with bounded measurable factors in
$(a,\ell,\Theta,\eta)$ of compact support in $(a,\ell)$, $D$ is
closable in $L^2(Q)$ by Lemma~\ref{src:weighted-cylinders}.
Write $D_Q$ for its closure and set
\begin{equation}\label{src:closed-energy}
 \begin{aligned}
 \mathcal D&=\{F\in L^2(\mu):\Phi^*F\in\operatorname{Dom}D_Q\},
 \qquad \nabla F=D_Q\Phi^*F,\\
 \mathcal E(F,G)&=\tfrac12\langle\nabla F,\nabla G\rangle_{L^2(Q;H)},
 \qquad F,G\in\mathcal D .
 \end{aligned}
\end{equation}
Let $\mathcal C_{\rm ext}$ be the real span of
$\chi(\ell,b_0)\varphi(b_1/c,\ldots,b_N/c)$ with
$\chi\in C_c^\infty(\mathbb R\times\mathbb C)$,
$\varphi\in C_b^\infty(\mathbb C^N)$, $N\ge1$, using real coordinates
and real-valued functions.

\Needspace{13\baselineskip}
\begin{theorem}\label{src:thm:regularity}
\textup{(i)} For fixed $(\Theta,\eta)$, $1<p<\infty$ and $\sigma>1$,
\[
 c_n\in\mathbb D^{1,p}\quad(n\ge0),\qquad
 F_*(e^{i\theta})-e^{i\theta}\in\mathbb D^{1,p}(H^{-\sigma}(S^1)).
\]
With $C(\kappa)$ independent of $(\Theta,\eta)$,
\begin{equation}\label{src:main-coefficient-bound}
 \sum_{n=0}^N\|Dc_n\|_H^2\le C(\kappa)(N+1)^2,
 \qquad N\ge0,\quad\mathbb P\text{-a.s.}
\end{equation}
\noindent\textup{(ii)} On the unrooted loop space,
\[
 \mathcal C_{\rm ext}\subset\mathcal D,\qquad
 \overline{\mathcal C_{\rm ext}}^{\,L^2(\mu)}=L^2(\mu),\qquad
 \nabla:\mathcal D\subset L^2(\mu)\longrightarrow L^2(Q;H)
 \ \text{is closed}.
\]
The pair $(\mathcal E,\mathcal D)$ is a nonzero Dirichlet form.
\end{theorem}

Baverez and Jego \cite[Theorems~1.4 and 4.1]{BJ} differentiate along
conformal deformations. Here only $B$ varies, with $(a,\ell,\Theta,\eta)$
fixed. Which coefficient variations can this produce at the circle?

\subsection{Driving controls at the circle}\label{intro:circle}

Fix $a=1$ and $\ell=\Theta=\eta=0$. For $h\in H$ and real
$\varepsilon$ near zero, solve
\eqref{src:entrance-sde}--\eqref{src:reverse-ode} deterministically
with $B^\varepsilon(s)=\varepsilon\int_0^s h_r\,dr$, using the entrance
limit in Appendix~\ref{app:circular-entrance}.
At $\varepsilon=0$ we have $F_*(z)=z-1$. For the directional
derivative at the zero path we use the notation
\begin{equation}\label{intro:deterministic-variation}
 f^\varepsilon(z)=1+F_*(z;B^\varepsilon)
     =z+\sum_{j\ge0}b_j^\varepsilon z^{-j},\qquad
 D_0 b_j[h]=\left.\partial_\varepsilon b_j^\varepsilon\right|_0,\qquad
 D_0 f(z)[h]=\left.\partial_\varepsilon f^\varepsilon(z)\right|_0 .
\end{equation}

For a complex sequence $(a_m)_{m\ge2}$, prescribe the variation
$\overline{a_m}$ of $b_{m-1}$. The associated formal real Fourier
series $u$ has coefficients $u_m=\widehat u(m)$ given by
\begin{equation}\label{round:welding}
 u_m=-ia_m,\qquad u_{-m}=\overline{u_m}\quad(m\ge2),
 \qquad u_0=u_{\pm1}=0 .
\end{equation}
Write $h_u$ for the realizing control when it exists and is unique.

\Needspace{10\baselineskip}
\begin{theorem}\label{round:thm:source}
For the prescribed variations,
\begin{equation}\label{round:energycondition}
 \exists\,h\in H:\ D_0b_{m-1}[h]=\overline{a_m}\ (m\ge2)
 \quad\Longleftrightarrow\quad
 \sum_{m\ge2}(m^3-m)|a_m|^2<\infty .
\end{equation}
When the series converges, the solution $h_u$ is unique and
\begin{equation}\label{round:sourceenergy}
 \|h_u\|_H^2=\frac4\kappa\sum_{m\ge2}(m^3-m)|a_m|^2,
 \qquad D_0b_0[h_u]=-\sum_{m\ge2}\overline{a_m}.
\end{equation}
\end{theorem}

For a polynomial $v(z)=\sum_{m\ge2}a_m z^{m+1}$ and
$\phi_s=\mathrm{id}+sv$ with $s$ real, $u$ is the angular velocity
of $g_{\phi_s(S^1)}\circ\phi_s|_{S^1}$. The corresponding change of
$b_{m-1}$ is $\overline{a_m}$ by \eqref{bridge:exterior-var}.
The cost is
$\frac2\kappa\sum_{|m|\ge2}(|m|^3-|m|)|u_m|^2$,
the squared Weil--Petersson norm at the identity up to scale
\cite[Part~II, (5)]{NagVerjovsky}.
Wang \cite[\S2.3.3]{WangWhy} asks why a law of random curves encodes
this geometry. In \eqref{round:sourceenergy} the weights come from the
$L^2$ norm of the control. For polynomial $v$ the variation of the
driving drift recovers $h_u$ up to a constant by
\eqref{round:bridge-kernel}. This leads us to the Schwarzian integral
in the conformal change of law.

\subsection{The projective action}

Root and orient a bounded Jordan loop $\Gamma$. For $t<\ell$ let
$K_t$ be the prefix of log capacity $t$ and $e^{i\lambda_t}$ its
driving point. Set $K_\ell=K_\Gamma$. Let $\phi$ be a holomorphic
embedding near $K_\Gamma$. For $t\le\ell$ write $f_t$ for the exterior
map of $K_t$ and $g_t^\phi$ for the inverse exterior map of $\phi(K_t)$. Put
\[
 e^{ik_t^\phi(x)}=(g_t^\phi\circ\phi\circ f_t)(e^{ix}),\qquad
 \ell_\phi(t)=\log\operatorname{cap}\phi(K_t).
\]
Use exterior limits and continuous lifts with $k_t^{\mathrm{id}}(x)=x$.
For locally univalent $f$ and a lift $k$ put
\begin{equation}\label{intro:projective-schwarzian}
 Sf=f'''/f'-\tfrac32(f''/f')^2,\qquad
 S_{\rm pr}(k)=Sk+\tfrac12((k')^2-1).
\end{equation}
Call $\phi=\mathrm{id}+h$ a controlled step at a filling $K$ if $h$
is holomorphic on a neighborhood $U$ of $K$ and some
$\chi\in C_c^\infty(U)$ satisfies $\chi=1$ near $K$ and
$\|D_{\mathbb R}(\chi h)\|_\infty<1/2$, using the operator norm
of the real differential. For a controlled step at $K_\Gamma$, set
\begin{equation}\label{mixed:A}
 \mathcal A_\Gamma(\phi)=-4\int_{-\infty}^{\ell(\Gamma)}
                  S_{\rm pr}(k_t^\phi)(\lambda_t)\,dt .
\end{equation}
For the stopped integral see \cite[Lemma~3.4]{ZhanLoop}.
Proposition~\ref{mixed:prop:cocycle} gives convergence and independence
of the traversal. Formula~\eqref{mixed:law} relates it to the loop measure.

Let $(\phi_\tau)$ be a holomorphic family of controlled steps on a common
neighborhood of $K_\Gamma$, with $\tau$ in a polydisk in $\mathbb C^q$. Put
\[
 \Gamma_\tau=\phi_\tau\Gamma,\qquad \mathcal A(\tau)=\mathcal A_\Gamma(\phi_\tau),
 \qquad v_i=(\partial_{\tau_i}\phi_\tau)\circ\phi_\tau^{-1},\quad 1\le i\le q .
\]
For $v$ holomorphic near $K_{\Gamma_\tau}$ take its exterior coefficients
\begin{equation}\label{mixed:V}
 V_v(\zeta)=\frac{v(f_{\Gamma_\tau}(\zeta))}{f_{\Gamma_\tau}'(\zeta)}
    =\sum_{j\in\mathbb Z}V_{v,j}\zeta^j\qquad(1<|\zeta|<1+\delta)
\end{equation}
for some $\delta>0$. Fields are identified if they agree near the
filling. Write $\mathfrak p=\operatorname{span}_{\mathbb C}\{1,z,z^2\}$
for the infinitesimal M\"obius fields.

\Needspace{10\baselineskip}
\begin{theorem}\label{mixed:thm:variation}
The action $\mathcal A$ is smooth. At each $\tau$, for $1\le i,j\le q$,
\begin{equation}\label{mixed:hess}
 \partial_{\bar\tau_j}\partial_{\tau_i}\mathcal A(\tau)
   =2\sum_{n\ge2}(n^3-n)V_{v_i,n+1}\overline{V_{v_j,n+1}} .
\end{equation}
For $v$ holomorphic near $K_{\Gamma_\tau}$,
\[
 V_{v,n+1}=0\quad(n\ge2)\qquad\Longleftrightarrow\qquad v\in\mathfrak p .
\]
\end{theorem}

For $\phi_\tau=\mathrm{id}+\tau v$ let
$u=\partial_s k_\ell^{\phi_s}|_{s=0}$ with $s$ real.
At zero, \eqref{mixed:hess} gives the squared Weil--Petersson norm
of $u$ at the identity modulo M\"obius fields, up to scale
\cite[Part~II, (5)]{NagVerjovsky}, \cite[Part~I, Remark~4.4]{TT}.
At the circle the mixed variation for the polynomials of
Section~\ref{intro:circle} is $\kappa\|h_u\|_H^2/2$.

On finite-energy loops, the Loewner energy is the universal Liouville
action divided by $\pi$ \cite{WangEnergy}, hence a Weil--Petersson
K\"ahler potential up to scale \cite[Part~II, Theorem~5.1]{TT}.
Formula~\eqref{mixed:hess} also holds at infinite energy.

The Virasoro cocycle in \cite[(1.16)]{BJ} already gives $n^3-n$
on the pair $z^{n+1}\partial_z,z^{1-n}\partial_z$.
In \cite{Cai,CaiDiffusion} the Weil--Petersson inner product defines
the welding gradient. The map in \cite[Theorems~1.1--1.2]{CaiDriver}
takes a Weil--Petersson welding to its driver. Here the Brownian
control norm determines the admissible exterior variations and their cost.
For relative entropy and quasi-invariance see \cite{CHOY,FanCM,FanSungWeld}.

\paragraph{Organization.}
Section~\ref{pre:section} recalls the loop measures.
Sections~\ref{src:section}--\ref{mixed:sec} prove
Theorems~\ref{src:thm:regularity}--\ref{mixed:thm:variation}, respectively.
The appendices contain the lemma proofs.

\section{Preliminaries}\label{pre:section}

\subsection{Rooted loops and their prefixes}\label{pre:prefixes}
Write $\mu_a^{1,\mathrm{or}}$ and $\mu^{\mathrm{or}}$ for Zhan's
oriented rooted and unrooted loop measures. Their trace measures
are $\mu_a^1$ and $\mu$ from Section~\ref{route:sec}.
Zhan constructs these measures in \cite[Theorems~4.1--4.2]{ZhanLoop}.
For $0<\kappa\le4$ the unrooted loops are simple
\cite[Section~1]{CarfagniniWang}. For the event $E$ of nonsimple loops,
the marking identity \cite[(4.6)]{ZhanLoop} gives
\[
 \int_{|a|<1}\mu_a^{1,\mathrm{or}}(E)\,dA(a)
 =\int_E M_\Gamma(\mathbb D)\,\mu^{\mathrm{or}}(d\Gamma)=0.
\]
By translation covariance, $\mu_a^{1,\mathrm{or}}(E)=0$ for every $a$.
For $a\in\mathbb C$ and $r>0$, \cite[Theorem~4.1(vi)]{ZhanLoop} gives
\[
 \mu_a^1\{\operatorname{diam}\Gamma>r\}=C_\kappa r^{d-2},
 \qquad 0<C_\kappa<\infty .
\]
In particular, the rooted loops are bounded almost everywhere.

Parametrize a traversal rooted at $a$ by log capacity
$-\infty<t<\ell=\log c(\Gamma)$, with $\gamma(-\infty)=a$.
Let $K_t$ be its filled prefix, and let $f_t$ and $g_t=f_t^{-1}$
be the normalized exterior map of $K_t$ and its inverse. Thus
$f_t(z)=e^tz+O(1)$ at infinity. The driving angle $\lambda_t$ and
the root angle $q_t$ correspond to the tip and root prime ends, so
\[
 \gamma(t)=f_t(e^{i\lambda_t}),\qquad a=f_t(e^{iq_t}).
\]
The boundary values are radial limits. Let $X_t\in(0,2\pi)$ be the
representative of $\lambda_t-q_t$ modulo $2\pi$. On driving paths set
\[
 \mathcal F_t=\sigma(e^{i\lambda_u},e^{iq_u},X_u:u\le t),
\]
with all three coordinates sent to a cemetery state for $t\ge\ell$.
For fixed $a$ and $u\le t<\ell$, let $Z^{[u]}$ solve
\eqref{src:reverse-ode} with $\xi_s=e^{i\lambda_{u-s}}$.
For $|z|\ge r>1$, the reverse equation gives $|Z^{[u]}_S(z)|\ge r$.
Since $a\in K_v$, the area theorem and the omitted-point bound give
$f_v(w)=a+e^v(w+O_r(1))$ for $|w|\ge r$, uniformly in $v$
(see Lemma~\ref{src:lem:exterior-bounds}). Thus
\[
\begin{gathered}
 g_{u-S}\circ f_u=Z^{[u]}_S,\qquad
 f_u(z)=a+e^u\lim_{S\to\infty}e^{-S}Z^{[u]}_S(z),\\
 \gamma(u)=\lim_{m\to\infty}f_u((1+1/m)e^{i\lambda_u}).
\end{gathered}
\]
Continuous dependence of the finite flow on its driver and evaluation
at rational times thus recover the ordered prefix measurably.

Conversely, kernel convergence makes $f_u$ measurable in the simple arc
$K_u$. For $p\in\{a,\gamma(u)\}$ let $j_m(p)$ be the least minimizer of
$|f_u((1+1/m)e^{2\pi i j/m})-p|$ over integers $0\le j<m$.
Since $f_u$ extends continuously to the circle and each endpoint
has a unique prime end,
\[
 (e^{2\pi i j_m(a)/m},e^{2\pi i j_m(\gamma(u))/m})
 \longrightarrow (e^{iq_u},e^{i\lambda_u}).
\]
We regard $\mu_a^{1,\mathrm{or}}$ as a measure
on the driving path space.

Write $\nu_\kappa^{\mathrm{whole}}$ for the law of whole-plane
SLE$_\kappa(2)$ from $0$ to $\infty$ with force point at $0$, and
for the corresponding law on driving paths indexed by $t\in\mathbb R$.
Write $dB_t^+$ for Brownian increments, so that for each $t_0\in\mathbb R$,
$(B^+_{t_0+s}-B^+_{t_0})_{s\ge0}$ is a standard Brownian motion independent
of $\mathcal F_{t_0}$. In log capacity time \cite[(3.4)--(3.6)]{ZhanLoop},
\begin{equation}\label{src:forward-force}
 dX_t=\sqrt\kappa\,dB_t^++2\cot(X_t/2)\,dt,
 \qquad dq_t=-\cot(X_t/2)\,dt,
 \qquad \lambda_t=q_t+X_t\pmod{2\pi}.
\end{equation}
The stationary diffusion $X$ has semigroup $P_s$,
generator $L_+$ and reversible law $\pi_+$, where
\begin{equation}\label{src:stationary}
 L_+=\frac\kappa2\partial_x^2+2\cot(x/2)\partial_x,
 \quad
 \pi_+(dx)=Z_\kappa^{-1}\sin(x/2)^{8/\kappa}\,dx,
 \quad Z_\kappa=\int_0^{2\pi}\sin(x/2)^{8/\kappa}\,dx.
\end{equation}
For stationarity see \cite[proof of Theorem~4.1(vi)]{ZhanLoop}.
With $p_+=d\pi_+/dx$, reversibility follows from
$L_+f=(\kappa/2)p_+^{-1}(p_+ f')'$.
A simultaneous rotation of the two angles fixes the path $X$.
Averaging over rotations therefore gives, for fixed $t$ and bounded
measurable $F:S^1\to\mathbb R$,
\[
 \mathbb E_{\nu_\kappa^{\mathrm{whole}}}
 \left[F(e^{iq_t})\mid\sigma(X_u:u\in\mathbb R)\right]
 =\frac1{2\pi}\int_0^{2\pi}F(e^{i\theta})\,d\theta
 \quad \nu_\kappa^{\mathrm{whole}}\text{-a.s.}
\]

To express the rooted prefix density, let $\widehat c$ be the Green
function constant in \cite[(2.2)]{ZhanLoop} and set
\[
 b=8/\kappa-1,\qquad h_\kappa(x)=\sin(x/2)^{-b},\qquad
 A_\kappa=2^{-\alpha}/\widehat c .
\]
We use the prefix formula of \cite[(4.10), (4.19), (4.28)]{ZhanLoop}.

\begin{proposition}\label{pre:prefix}
For every $t\in\mathbb R$, the driving prefix measures satisfy
\begin{equation}\label{src:prefix-density}
 \left.(\mathbf1_{\{t<\ell\}}\mu_0^{1,\mathrm{or}})\right|_{\mathcal F_t}
 =A_\kappa e^{-\alpha t}h_\kappa(X_t)
                 \left.\nu_\kappa^{\mathrm{whole}}\right|_{\mathcal F_t}.
\end{equation}
\end{proposition}

\begin{proof}
Both endpoints of a proper simple prefix are accessible from its
complement. Thus the survival event in \cite[(4.19), (4.28)]{ZhanLoop}
is $\{t<\ell\}$. Integrating out the chordal probability kernel leaves
the weight in \cite[(4.10)]{ZhanLoop},
\[
 \frac{2^{\kappa/8+8/\kappa-2}}{\widehat c}\,
 e^{(d-2)t}|e^{i\lambda_t}-e^{iq_t}|^{1-8/\kappa}
 = A_\kappa e^{-\alpha t}h_\kappa(X_t),
\]
since $|e^{i\lambda_t}-e^{iq_t}|=2\sin(X_t/2)$.
\end{proof}

\subsection{Marking by natural length}
For distinct $a,z\in\mathbb C$, let $\nu_{a,z}^{\#}$ be the trace law of
two-sided whole-plane SLE$_\kappa$ from $a$ to $a$ through $z$.
We use the two marking identities in
\cite[Theorems~4.1--4.2]{ZhanLoop}.

\begin{proposition}\label{pre:palm}
On traces with marked points,
\begin{align}
 \mu_a^1(d\Gamma)M_\Gamma(dz)
    &=|z-a|^{2d-4}\nu_{a,z}^{\#}(d\Gamma)\,dA(z),
       \label{pre:two-point-palm}\\
 \mu(d\Gamma)M_\Gamma(da)
    &=\mu_a^1(d\Gamma)\,dA(a).\label{src:palm}
\end{align}
For every $a\in\mathbb C$,
\[
 0<L(\Gamma)=M_\Gamma(\Gamma)<\infty
 \qquad\mu_a^1\text{-a.e. and }\mu\text{-a.e.}
\]
\end{proposition}

\begin{proof}
Project \cite[(4.1), (4.6)]{ZhanLoop} onto traces, retaining the
marked points. This preserves $M_\Gamma$ and gives both identities.
By \cite[Theorem~4.1(i)]{ZhanLoop}, rooted loops admit a parametrization
by Minkowski content, so their natural length is positive.
For $R>0$, \eqref{pre:two-point-palm} gives
\begin{equation}\label{pre:positive-length}
 \int_{\{\operatorname{diam}\Gamma\le R\}}M_\Gamma(\Gamma)\,\mu_a^1(d\Gamma)
 \le\int_{|z-a|\le R}|z-a|^{2d-4}\,dA(z)
 =\frac{2\pi R^{2d-2}}{2d-2}<\infty .
\end{equation}
Rooted loops are bounded almost everywhere. Both boundedness and the
length assertion pass to $\mu$ since
$\mu\ll\int_{\mathbb C}\mu_a^1\,dA(a)$
by \cite[proof of Theorem~4.2(i)]{ZhanLoop}.
\end{proof}

\subsection{Natural parametrization}
To bound the reciprocal of natural length, we use two-sided whole-plane
SLE$_\kappa$ from $\infty$ to $\infty$ through $0$. Let $\mathbb P_\gamma$
denote its law in natural time, with $\gamma(0)=0$. By reversibility,
its positive-time half has law $\nu_\kappa^{\mathrm{whole}}$ after
reparametrization by log capacity \cite[Section~2.2]{HoldenYuan}.
Write $\mathbb E_\gamma$ for expectation and
$\tau_r=\inf\{u\ge0:|\gamma(u)|=r\}$. We use the moment estimate
of \cite[Proposition~3.10]{HoldenYuan}.

\begin{proposition}\label{pre:natural-time}
There are $c_*>0$ and $C<\infty$ such that for all $s<t$,
\begin{equation}\label{pre:diameter-exponential}
 \mathbb E_\gamma\exp\left\{c_*
 \left(\frac{\operatorname{diam}\gamma[s,t]}{(t-s)^{1/d}}
 \right)^{d/(d-1)}\right\}=C .
\end{equation}
Consequently, for $r,u>0$,
\begin{equation}\label{pre:natural-small-tail}
 \mathbb P_\gamma(\tau_r\le u)
 \le C\exp\{-c_*r^{d/(d-1)}u^{-1/(d-1)}\}.
\end{equation}
\end{proposition}

\begin{proof}
By \cite[Proposition~3.10]{HoldenYuan} the expectation on $[0,1]$
is finite for some $c_*>0$. It has the same value $C$ on every interval
since \cite[Corollary~4.7]{ZhanLoop} gives
\[
 (\gamma(s+ut)-\gamma(s))_{t\in\mathbb R}
 \stackrel{\rm law}{=}(u^{1/d}\gamma(t))_{t\in\mathbb R}
 \qquad(s\in\mathbb R,\ u>0).
\]
Apply Markov's inequality in \eqref{pre:diameter-exponential} on $[0,u]$
and use $\{\tau_r\le u\}\subset\{\operatorname{diam}\gamma[0,u]\ge r\}$.
\end{proof}

\section{Malliavin calculus on SLE loops}\label{src:section}

The rooted prefix law determines the reverse driving process. We
differentiate the resulting exterior map in the Brownian coordinate
and use the marking identity to pass to unrooted loops.

\subsection{The reverse Brownian representation}

Equip $\mathcal J$ with the Hausdorff metric $d_{\rm H}$ and put
\[
 \mathbf b(\Gamma)=(\ell,b_0,b_1/c,b_2/c,\ldots),\qquad
 L_n(\Gamma)=n^{2-d}\int_{\mathbb C}
             \mathbf1_{\{\operatorname{dist}(z,\Gamma)<1/n\}}\,dA(z).
\]
Use $L(\Gamma)=\lim_{n\to\infty}L_n(\Gamma)$ whenever the limit
exists in $(0,\infty)$, and set $L(\Gamma)=1$ otherwise.
The next two lemmas are proved in Appendix~\ref{app:source-coordinates}.

\begin{lemma}\label{src:coefficient-space}
The map $\mathbf b$ is a measurable isomorphism from
$(\mathcal J,\mathcal B(\mathcal J,d_{\rm H}))$ onto a measurable subset
of $\mathbb R\times\mathbb C^{\mathbb N_0}$, with
\[
 \mathcal B(\mathcal J,d_{\rm H})=\sigma(\mathbf b)=\mathcal B_{\mathcal J}.
\]
The natural length $L$ and the normalized boundary parametrization
$\Gamma\mapsto f_\Gamma|_{S^1}\in C(S^1;\mathbb C)$ are measurable.
\end{lemma}

Let $G(z)=z+c_0+\sum_{n\ge1}c_nz^{-n}$ be univalent on $\mathbb D^*$.
Set $K=\widehat{\mathbb C}\setminus G(\mathbb D^*)$ and $b_0=cc_0$
for the rescaled map $cG$, $c>0$.

\begin{lemma}\label{src:lem:exterior-bounds}
For $1<|z|<\infty$ and $w_0\in K$,
\begin{align}
 \sum_{n\ge1}n|c_n|^2&\le1,\label{src:area-theorem}\\
 |G'(z)-1|&\le (|z|^2-1)^{-1},\label{src:area-derivative}\\
 |c_0-w_0|&\le2.\label{src:omitted}
\end{align}
In particular,
\[
 \operatorname{cap}(cK)=c,\qquad cK\subset\overline B(b_0,2c),\qquad
 \operatorname{diam}(cK)\le4c.
\]
\end{lemma}

For any continuous driver $\xi_s\in S^1$, put $r=|z|>1$ and
$R_s=|Z_s(z)|$. Equation~\eqref{src:reverse-ode} gives
\begin{equation}\label{src:radial-growth}
 \dot R_s=\frac{R_s(R_s^2-1)}{|Z_s-\xi_s|^2}
       \ge\frac{R_s(R_s-1)}{R_s+1}.
\end{equation}
Since $\frac d{ds}\log((R_s-1)^2/R_s)\ge1$,
\begin{equation}\label{src:radial-lower}
 R_s\ge r,\qquad (R_s-1)^2\ge(r-1)^2e^s.
\end{equation}
For $F^s=e^{-s}Z_s$ and $U\ge S$,
\begin{equation}\label{src:map-tail}
 \partial_s F^s(z)=2e^{-s}\frac{\xi_s Z_s(z)}{Z_s(z)-\xi_s},
 \qquad |F^U(z)-F^S(z)|\le\frac{2r}{r-1}e^{-S}.
\end{equation}
Thus $F^S-z$ converges locally uniformly on $\mathbb D^*$ to $F_*-z$,
bounded at infinity. Each $F^S$ is injective by uniqueness of the flow
and omits zero by \eqref{src:radial-growth}. Since $F_*(z)=z+O(1)$,
Hurwitz's theorem gives both properties for $F_*$.

To identify the reverse angle, we compare the stationary semigroup
$P_s$ in \eqref{src:stationary} with the forward semigroup of surviving
prefixes. Introduce the probability measures
\[
 \pi_-(dx)=\tfrac14\sin(x/2)\,dx,\qquad
 \bar\nu=\tfrac12(\delta_0+\delta_{2\pi}).
\]
Let $P_s^-$ denote the transition kernel on $(0,2\pi)$ of the diffusion
with generator $L_-$, killed on reaching an endpoint, where
\begin{equation}\label{src:killed-generator}
 L_-=h_\kappa^{-1}L_+(h_\kappa\,\cdot)-\alpha
     =\tfrac\kappa2\partial_x^2+\tfrac{\kappa-4}{2}\cot(x/2)\partial_x .
\end{equation}
Write $\beta(x)=2\cot(x/2)$. For $0<x<2\pi$, let $Y^x$ solve
\eqref{src:entrance-sde} with initial value $x$. At $0$ and $2\pi$
we use the entrance extension of $P_s$ constructed in
Appendix~\ref{app:angle-diffusion}.

\begin{lemma}\label{src:angle-kernels}
For $x\in[0,2\pi]$, the solution $Y^x$ is strong and pathwise unique,
and
\[
 \mathbb P\{0<Y_s^x<2\pi\ \text{for every }s>0\}=1 .
\]
For $s>0$ and $0<x<2\pi$,
\begin{align}
 P_s^-(x,dy)&=e^{-\alpha s}h_\kappa(y)P_s(x,dy)/h_\kappa(x),\label{src:killed-kernel}\\
 h_\kappa\pi_+&=(4/Z_\kappa)\pi_-,\qquad \pi_-P_s^-=e^{-\alpha s}\pi_-,
           \label{src:qsd}\\
 \pi_-&=\alpha\int_0^\infty e^{-\alpha s}\bar\nu P_s\,ds .
           \label{src:resolvent}
\end{align}
\end{lemma}

We now identify the driving angles under the product measure $Q_0$
of \eqref{src:product-source} using \eqref{src:resolvent}.

\begin{proposition}\label{src:prop:source}
For $Q_0$-almost every $(a,\ell,\Theta,\eta,B)$,
\[
 \Phi\in\mathcal J,\quad a\in\Phi,\quad f_\Phi=a+e^\ell F_*,
 \quad 0<L(\Phi)<\infty .
\]
The image measures satisfy
\begin{equation}\label{src:unrooting}
 (a,\Phi)_*Q_0=dA(a)\,\mu_a^1(d\Gamma),\qquad \Phi_*Q=\mu.
\end{equation}
\end{proposition}

\begin{proof}
Integrating \eqref{src:prefix-density}, using \eqref{src:qsd} and
translation invariance, gives $M_\kappa=4A_\kappa/Z_\kappa$ and
\begin{equation}\label{src:alive-mass}
 \mu_a^{1,\mathrm{or}}\{\ell>t\}=M_\kappa e^{-\alpha t},\qquad
 \ell_*\mu_a^{1,\mathrm{or}}(dr)=M_\kappa\alpha e^{-\alpha r}\,dr.
\end{equation}

Factor the explicit product measure as $Q_0=dA(a)Q_{0,a}$, where
$Q_{0,a}$ is the $\sigma$-finite measure in $(\ell,\Theta,\eta,B)$.
Under this construction take $X_t=Y_{\ell-t}$ on $\{t<\ell\}$ and the
cemetery state thereafter. Equation~\eqref{src:resolvent} gives
\[
 Q_{0,a}(X_t\in dx,t<\ell)
 =M_\kappa\alpha\int_t^\infty e^{-\alpha r}\bar\nu P_{r-t}(dx)\,dr
 =M_\kappa e^{-\alpha t}\pi_-(dx).
\]
For $0=u_0<u_1<\cdots<u_m$, the Markov property yields
\begin{equation}\label{src:reverse-marginal}
 Q_{0,a}\{X_{t-u_j}\in dx_j,\ 0\le j\le m,\ t<\ell\}
 =M_\kappa e^{-\alpha t}\pi_-(dx_0)
       \prod_{j=1}^mP_{u_j-u_{j-1}}(x_{j-1},dx_j).
\end{equation}
By reversibility of $P_s$ and
\[
 A_\kappa e^{-\alpha t}h_\kappa(x_0)\pi_+(dx_0)
 =M_\kappa e^{-\alpha t}\pi_-(dx_0),
\]
the prefix law \eqref{src:prefix-density} has exactly the cylinder
measure in \eqref{src:reverse-marginal}.

For $s>0$ define $q_{\ell-s}$ and $\lambda_{\ell-s}$ by
\begin{equation}\label{src:reverse-q}
 \begin{aligned}
 q_{\ell-s}&=\Theta-\eta+\int_0^s\cot(Y_u/2)\,du
           =\Theta-\eta+\tfrac12(Y_s-\eta-\sqrt\kappa B_s),\\
 \lambda_{\ell-s}&=q_{\ell-s}+Y_s=\Lambda_s\pmod{2\pi}.
 \end{aligned}
\end{equation}
On $\{t<\ell\}$ normalize both measures by their common mass
$M_\kappa e^{-\alpha t}$. Under the source law $e^{iq_t}$ is uniform
conditionally on $(X_v)_{v\le t}$ by independence of $\Theta$.
The rooted prefix has the same conditional phase law by rotation
invariance and \eqref{src:prefix-density}. On either path, for $v\le t$,
\[
 q_v\equiv q_t+\int_v^t\cot(X_r/2)\,dr,\qquad
 \lambda_v\equiv q_v+X_v\pmod{2\pi}.
\]
Thus \eqref{src:reverse-marginal} determines the joint law of both
angles before $t$. For $E\in\mathcal F_t$ and $u>t$,
\[
 \mathbf1_E\mathbf1_{\{t<\ell\le u\}}
 =\mathbf1_E\mathbf1_{\{t<\ell\}}-\mathbf1_E\mathbf1_{\{u<\ell\}} .
\]
On $\{\ell>-n\}$ both measures have mass $M_\kappa e^{\alpha n}$.
Inserting $-n$ among the observation times gives equality on all
cylinders, including those with a first cemetery coordinate.
Since $\ell=\sup\{t\in\mathbb Q:t<\ell\}$ and the paths are continuous
before killing, the rational coordinates determine the killed path.
Letting $n\to\infty$ identifies the two driving measures.

On the common driving-path law, the phase $e^{i\lambda_{\ell-s}}$
extends to $s=0$ by \eqref{src:reverse-q}. For a simple rooted traversal,
the kernel at infinity of the prefix exteriors is the unbounded
component $\widehat{\mathbb C}\setminus K_\Gamma$ of the complement of
the completed trace. Hence
$f_u\to f_\Gamma$ locally uniformly at closing. For fixed $S>0$,
$g_{\ell-S}\circ f_u$ is the reverse flow driven by
$(e^{i\lambda_{u-r}})_{0\le r\le u-\ell+S}$, by \eqref{src:reverse-ode}.
Continuity of the flow in the driver and the terminal time gives
\[
 g_{\ell-S}\circ f_u\longrightarrow Z_S
 \qquad\text{locally uniformly as }u\uparrow\ell.
\]
For all sufficiently large $S$, \eqref{src:radial-lower} gives
$|Z_S(z)|\ge2$. The omitted-point and area bounds of
Lemma~\ref{src:lem:exterior-bounds} then give
$f_{\ell-S}(w)=a+e^{\ell-S}(w+O(1))$ for $|w|\ge2$, with a uniform
$O(1)$ bound. Hence
\[
 f_\Gamma(z)=f_{\ell-S}(Z_S(z))
   =a+e^\ell F^S(z)+O(e^{\ell-S})\longrightarrow a+e^\ell F_*(z).
\]
By contour integration the coefficients of $a+e^\ell F_*$ are
measurable. Apply $\mathbf b^{-1}$ to their normalized coordinates on
$\mathbf b(\mathcal J)$ and assign a fixed loop elsewhere
(Lemma~\ref{src:coefficient-space}). The driving law gives
$(a,\Phi)_*Q_0=dA(a)\,\mu_a^1(d\Gamma)$. By Proposition~\ref{pre:palm},
$0<L(\Phi)=M_\Phi(\Phi)<\infty$ $Q_0$-almost everywhere and
\eqref{src:palm} yields
\[
 \Phi_*Q(d\Gamma)
 =\int_{\mathbb C}\frac{\mu_a^1(d\Gamma)}{L(\Gamma)}\,dA(a)
 =\frac{M_\Gamma(\Gamma)}{L(\Gamma)}\,\mu(d\Gamma)=\mu(d\Gamma).
\]
\end{proof}

\subsection{The terminal Loewner map}
Fix $(\Theta,\eta)$ and $1<p<\infty$. For $G\in\mathbb D^{1,p}$,
write $D_tG=(DG)(t)$ for almost every $t>0$. We differentiate the
driving angle and then the reverse flow. Both proofs are in
Appendix~\ref{app:source-differentiation}.

\begin{lemma}\label{src:lem:entrance-differential}
For each $s>0$, $Y_s,\Lambda_s\in\mathbb D^{1,p}$. For
$dt\otimes\mathbb P$-almost every $(t,\omega)$,
\begin{align}
 D_tY_s&=\sqrt\kappa\,\mathbf1_{\{0<t\le s\}}
       \exp\left\{-\int_{t\wedge s}^s\csc^2(Y_u/2)\,du\right\},
       \label{src:DY}\\
 D_t\Lambda_s&=\tfrac32D_tY_s-
             \tfrac{\sqrt\kappa}{2}\mathbf1_{\{t\le s\}}.
       \label{src:DLambda}
\end{align}
In particular,
\begin{equation}\label{src:phase-bound}
 \|DY_s\|_H^2\le\frac\kappa2(1-e^{-2s}),\qquad
 \|D\Lambda_s\|_H\le\frac32\sqrt{\kappa/2}
                              +\frac{\sqrt\kappa}{2}\sqrt s.
\end{equation}
\end{lemma}

For $1<|z|<\infty$, put $r=|z|$, $Z_s=Z_s(z)$ and $R_s=|Z_s|$.
Define the linearized coefficients
\begin{equation}\label{src:linear-coefficients}
 A_s(z)=1-\frac{2\xi_s^2}{(Z_s-\xi_s)^2},\quad
 C_s(z)=\frac{2i\xi_sZ_s^2}{(Z_s-\xi_s)^2},\quad
 E_{S,s}(z)=\exp\left\{\int_s^S(A_u(z)-1)\,du\right\}.
\end{equation}
Suppress $z$ in $A_s,C_s,E_{S,s}$ and take the versions
\eqref{src:DY}--\eqref{src:DLambda}.

\begin{lemma}\label{src:lem:finite-derivative}
For $S>0$, $F^S(z)\in\mathbb D^{1,p}$. Its derivative has a version
satisfying, almost surely for all $S>0$ and $1<|z|<\infty$,
\begin{align}
 DF^S(z)&=\int_0^S e^{-s}C_s E_{S,s}D\Lambda_s\,ds,
                                  \label{src:finite-derivative}\\
 \|DF^S(z)\|_H&\le C(\kappa)(1+(|z|-1)^{-1}).\label{src:finite-uniform}
\end{align}
\end{lemma}

\subsection{The weighted Wiener derivative}\label{sec:weighted-wiener}

Write $L=L(\Phi)$, so that $dQ=L^{-1}dQ_0$. To control both $L$
and its reciprocal, fix $R>0$ and $\ell_-<\ell_+$ and set
\begin{equation}\label{src:aux-blocks}
 \Omega_{R,\ell_-,\ell_+}=\{|a|\le R,\ \ell_-\le\ell\le\ell_+\}.
\end{equation}
Each such set $E=\Omega_{R,\ell_-,\ell_+}$ has finite $Q_0$-mass.
The proofs of the next two lemmas are in Appendix~\ref{app:weighted}.
\begin{lemma}\label{src:lem:length}
For every $p>0$,
\begin{equation}\label{src:weight-moments}
 \int_E L^{-p}\,dQ_0<\infty,
 \qquad \int_E L\,dQ_0<\infty.
\end{equation}
\end{lemma}

For $h\in H$ set $I_1(h)=\int_0^\infty h_s\,dB_s$. Let
$\mathcal C_{\rm src}$ be the real span of the cylinders
\[
 G=\chi_0(a,\ell,\Theta,\eta)\psi(I_1(h_1),\ldots,I_1(h_n)),
 \qquad h_j\in H,\quad\psi\in C_b^\infty(\mathbb R^n),
\]
where $\chi_0$ is bounded and measurable with compact support in
$(a,\ell)$. The Wiener derivative acts by
\[
 DG=\chi_0\sum_{j=1}^n\partial_j\psi(I_1(h_1),\ldots,I_1(h_n))h_j .
\]
For weighted Wiener derivatives see \cite{BouleauHirsch,FukushimaWeighted}.
More generally, let $G$ vanish outside $E$, with Brownian sections in $\mathbb D^{1,4}$
for almost every $(a,\ell,\Theta,\eta)$ under the auxiliary factor of
$Q_0$, and $(G,DG)\in L^4(Q_0;\mathbb R\times H)$.
Fix $\psi\in C^1(\mathbb R)$ with $\psi(0)=0$ and $\|\psi'\|_\infty<\infty$.

\begin{lemma}\label{src:weighted-cylinders}
The operator $D|_{\mathcal C_{\rm src}}$ is densely defined and
closable in $L^2(Q)$, with closure $D_Q$. For $G$ as above,
\begin{equation}\label{src:weighted-transfer}
 G\in\operatorname{Dom}D_Q,\qquad D_QG=DG .
\end{equation}
For $U\in\operatorname{Dom}D_Q$,
\[
 \psi(U)\in\operatorname{Dom}D_Q,\qquad D_Q\psi(U)=\psi'(U)D_QU .
\]
\end{lemma}

\subsection{Proof of Theorem~\ref{src:thm:regularity}}\label{src:sec:regularity-proof}

For part~\textup{(i)} fix $(\Theta,\eta)$, $1<p<\infty$ and $r>1$.
For $r\le|z|<\infty$ and $0\le s\le S$, \eqref{src:radial-lower} gives
\[
 |C_s|\le\frac{2r^2}{(r-1)^2},\qquad
 \int_s^\infty|A_u-1|\,du\le\frac{2e^{-s}}{(r-1)^2}.
\]
Hence $E_{S,s}\to E_{\infty,s}=\exp\{\int_s^\infty(A_u-1)\,du\}$
uniformly in $z$ for fixed $s$. By \eqref{src:phase-bound},
\[
 \|e^{-s}C_sE_{S,s}D\Lambda_s\|_H
 \le C_{\kappa,r}e^{-s}(1+\sqrt s).
\]
Dominated convergence in \eqref{src:finite-derivative} and
\eqref{src:map-tail} give, locally uniformly for $1<|z|<\infty$,
\begin{equation}\label{src:terminal-graph-limit}
 \begin{aligned}
 F^S(z)&\longrightarrow F_*(z)&&\text{in }L^p(\mathbb P),\\
 DF^S(z)&\longrightarrow\int_0^\infty e^{-s}C_sE_{\infty,s}D\Lambda_s\,ds
 &&\text{in }L^p(\mathbb P;H\otimes_{\mathbb R}\mathbb C).
 \end{aligned}
\end{equation}
Closedness of $D$ and \eqref{src:finite-uniform} yield
\begin{equation}\label{src:DF}
 F_*(z)\in\mathbb D^{1,p},\qquad
 \|DF_*(z)\|_H\le C(\kappa)(1+(|z|-1)^{-1}).
\end{equation}
In particular $DF_*(z)$ is the integral in \eqref{src:terminal-graph-limit}.
The finite-time integrands are holomorphic in $z$. The same bounds
give locally uniform convergence pathwise, so the limits are
holomorphic as well. Integrating in the graph norm on
$RS^1$, $R>1$, gives $c_n\in\mathbb D^{1,p}$ and
\begin{equation}\label{src:coefficient-contour}
 Dc_n=\frac1{2\pi i}\oint_{|z|=R}DF_*(z)z^{n-1}\,dz
      =\frac{R^n}{2\pi}\int_0^{2\pi}DF_*(Re^{i\theta})e^{in\theta}\,d\theta.
\end{equation}
On a common full-measure set for the countable radii used below,
Hilbert-valued Bessel's inequality and \eqref{src:DF} give
\begin{equation}\label{src:coeff-estimate}
 \sum_{n=0}^NR^{-2n}\|Dc_n\|_H^2
 \le\frac1{2\pi}\int_0^{2\pi}\|DF_*(Re^{i\theta})\|_H^2\,d\theta
 \le C(\kappa)(1+(R-1)^{-1})^2.
\end{equation}
Taking $R=1+(N+1)^{-1}$ yields $R^{2N}\le e^2$ and
\[
 \sum_{n=0}^N\|Dc_n\|_H^2\le C(\kappa)(N+1)^2,
\]
which proves \eqref{src:main-coefficient-bound}.
For $\sigma>1$, sum over $2^j(N+1)<n+1\le2^{j+1}(N+1)$ to obtain
\begin{equation}\label{src:negative-sobolev}
 \sum_{n>N}(n+1)^{-2\sigma}\|Dc_n\|_H^2
 \le C(\kappa)(N+1)^{2-2\sigma}\sum_{j\ge0}2^{(2-2\sigma)j}
 \longrightarrow0 .
\end{equation}
Since $F_*$ omits zero, Lemma~\ref{src:lem:exterior-bounds} gives
$|c_0|\le2$ and $\sum_{n\ge1}n|c_n|^2\le1$. Thus
\[
 \sum_{n>N}(n+1)^{-2\sigma}|c_n|^2\le (N+1)^{-1-2\sigma}.
\]
These deterministic bounds make $\sum_{n=0}^Nc_ne^{-in\theta}$
Cauchy in $\mathbb D^{1,p}(H^{-\sigma}(S^1))$ with limit
$F_*(e^{i\theta})-e^{i\theta}$.

We turn to part~\textup{(ii)}. Proposition~\ref{src:prop:source}
and \eqref{src:omitted} give
\begin{gather}
 c=e^\ell,\qquad b_0=a+e^\ell c_0,\qquad b_n=e^\ell c_n\quad(n\ge1),
                                      \label{src:coeff-pullback}\\
 |b_0-a|\le2e^\ell.                   \label{src:center-root}
\end{gather}
For $F=\chi(\ell,b_0)\varphi(b_1/c,\ldots,b_N/c)$ with
$\operatorname{supp}\chi\subset[\ell_-,\ell_+]\times\{|b_0|\le R\}$, put
$E=\Omega_{R+2e^{\ell_+},\ell_-,\ell_+}$. By \eqref{src:main-coefficient-bound} and the chain rule,
\[
 |\Phi^*F|+\|D\Phi^*F\|_H
 \le C_F\mathbf1_E\left(1+e^\ell\|Dc_0\|_H
                        +\sum_{j=1}^N\|Dc_j\|_H\right)\in L^4(Q_0).
\]
Joint measurability follows from \eqref{src:DY},
\eqref{src:terminal-graph-limit} and \eqref{src:coefficient-contour}. Equation~\eqref{src:weighted-transfer} gives
\[
 \Phi^*F\in\operatorname{Dom}D_Q,\qquad D_Q\Phi^*F=D\Phi^*F.
\]
Thus $\mathcal C_{\rm ext}\subset\mathcal D$.

For $N\ge1$, set
$E_N=\{\max(|\ell|,|b_0|)\le N\}$. On $\Phi^{-1}(E_N)$,
\eqref{src:center-root} gives $|a|\le N+2e^N$ and $|\ell|\le N$.
Thus \eqref{src:weight-moments} implies
\[
 \mu(E_N)=Q(\Phi^{-1}(E_N))
 \le\int_{\Omega_{N+2e^N,-N,N}}L^{-1}\,dQ_0<\infty.
\]
Let $F\in L^2(\mu)$ be orthogonal to $\mathcal C_{\rm ext}$. Choose
a smooth cutoff $0\le\chi_N(\ell,b_0)\le1$ equal to one on $E_N$
and supported in $E_{N+1}$. The signed measure $\chi_N F\,d\mu$ is
finite and annihilates the functions
\[
 u(\ell,b_0)v(b_1/c,\dots,b_m/c),\qquad m\ge1,\qquad
 u\in C_b^\infty(\mathbb R^3),\quad v\in C_b^\infty(\mathbb R^{2m}).
\]
Their span is a unital algebra generating $\sigma(\mathbf b)=
\mathcal B_{\mathcal J}$ by Lemma~\ref{src:coefficient-space}.
The monotone class theorem gives $\chi_N F=0$ $\mu$-almost everywhere.
Since $E_N\uparrow\mathcal J$, $F=0$ in $L^2(\mu)$.
This proves density of $\mathcal C_{\rm ext}$.

By \eqref{src:unrooting}, $\|\Phi^*F\|_{L^2(Q)}=\|F\|_{L^2(\mu)}$.
For $F_j\in\mathcal D$,
\[
 \begin{aligned}
 (F_j,\nabla F_j)\to(F,U)&\quad\text{in }L^2(\mu)\times L^2(Q;H)\\
 \Longrightarrow\quad
 (\Phi^*F_j,D_Q\Phi^*F_j)\to(\Phi^*F,U)&\quad\text{in }L^2(Q)\times L^2(Q;H).
 \end{aligned}
\]
Closedness of $D_Q$ gives $F\in\mathcal D$ and $\nabla F=U$.
Thus $\nabla$ and the form $\mathcal E$ are closed.

Let $\psi:\mathbb R\to\mathbb R$ satisfy $\psi(0)=0$ and
$|\psi(x)-\psi(y)|\le|x-y|$. If $\psi$ is smooth, then for $F\in\mathcal D$
Lemma~\ref{src:weighted-cylinders} gives
\[
 D_Q\Phi^*(\psi(F))=\psi'(\Phi^*F)D_Q\Phi^*F,
 \qquad \mathcal E(\psi(F),\psi(F))\le\mathcal E(F,F).
\]
For general $\psi$ take a smooth approximate
identity $\rho_n$ and set $\psi_n=\rho_n*\psi-(\rho_n*\psi)(0)$.
Then $|\psi_n'|\le1$ and $|\psi_n(F)|\le|F|$. Along a subsequence,
\[
 \psi_n(F)\longrightarrow\psi(F)\quad\text{in }L^2(\mu),\qquad
 \nabla\psi_n(F)\rightharpoonup U\quad\text{in }L^2(Q;H).
\]
Weak closedness of the graph gives $\psi(F)\in\mathcal D$ and
$\nabla\psi(F)=U$. Hence
\[
 \mathcal E(\psi(F),\psi(F))
 \le \liminf_n\mathcal E(\psi_n(F),\psi_n(F))\le\mathcal E(F,F).
\]

To show that $\mathcal E$ is nonzero, choose a countable family
$(F_j)_{j\ge1}\subset\mathcal C_{\rm ext}$ separating points of
$\mathcal J$, using smooth cutoffs on rational balls in the finite
coordinate spaces. If $\mathcal E(F_j,F_j)=0$ for every $j$, then
$D\Phi^*F_j=0$ for $Q_0$-almost every source point, since $Q\sim Q_0$.
The Wiener Poincar\'e inequality, applied to the Brownian sections,
gives, for almost every auxiliary value and every $j\ge1$,
\[
 \operatorname{Var}_{\mathbb P}(\Phi^*F_j)
 \le\mathbb E_{\mathbb P}\|D\Phi^*F_j\|_H^2=0.
\]
By Fubini for the product $Q_0$, choose $(a,\ell,\Theta,\eta)$
for which these variances vanish and the driving path generates the
Jordan trace $\Phi$ almost surely. The functions $F_j$ separate
traces, so $\Phi=\Gamma_0$ almost surely for a fixed $\Gamma_0$.
Once rooted at $a$, this trace has just two capacity-parametrized
traversals, one for each orientation. Each determines both prime ends
of every prefix and hence the path $Y$. The entrance equation gives
\[
 B_1=\frac1{\sqrt\kappa}
 \left(Y_1-\eta-2\int_0^1\cot(Y_u/2)\,du\right)
\]
on each traversal. Thus $B_1$ takes at most two deterministic values
on this Wiener section, contrary to $B_1\sim N(0,1)$. Hence
$\mathcal E(F_j,F_j)>0$ for some $j$.\qed

\section{Driving controls at the circle}\label{resp:section}

We compute the differential at the zero Brownian path, then invert it
by expanding a real control in the functions representing the Laurent
coefficient differentials.

\subsection{The circular arc and its first variation}
Use the circular perturbation \eqref{intro:deterministic-variation} at
$a=1$, $\ell=\Theta=\eta=0$.
At zero control, $\partial_s\cos(Y_s/2)=-\cos(Y_s/2)$.
Thus \eqref{src:entrance-sde}--\eqref{src:reverse-driver} give
\[
 \vartheta_s=\arccos(e^{-s}),\qquad
 Y_s=2\vartheta_s,\quad q_{-s}=\vartheta_s,\quad
 \lambda_{-s}=\Lambda_s=3\vartheta_s,\qquad
 ds=\tan\vartheta_s\,d\vartheta_s.
\]
Set $\rho_s=e^{-s}$ and $E_s=e^{2i\vartheta_s}$. For $s>0$ the exterior map at
capacity time $-s$ and its derivative are
\begin{equation}\label{round:arcmap}
 f_{-s}(\zeta)=
 \rho_s\zeta\frac{\zeta-E_s/\rho_s}{\zeta-\rho_sE_s},\qquad
 f_{-s}'(\zeta)=\rho_s
 \frac{(\zeta-e^{i\vartheta_s})(\zeta-e^{3i\vartheta_s})}
      {(\zeta-\rho_sE_s)^2}.
\end{equation}
For $s>0$ the two critical points $e^{i\vartheta_s},e^{3i\vartheta_s}$
map to $1,E_s^2$. Since
\[
 f_{-s}(E_se^{ix})=-E_s\frac{1-\rho_se^{ix}}{1-\rho_se^{-ix}},\qquad
 \max_x|\arg(1-\rho_se^{ix})|=\arcsin \rho_s=\tfrac\pi2-\vartheta_s,
\]
the image of $S^1$ is the arc $\{e^{ix}:4\vartheta_s\le x\le2\pi\}$.
The other preimage of $f_{-s}(\zeta)$ is
$E_s(\rho_s\zeta-E_s)/(\zeta-\rho_sE_s)$, which lies in $\mathbb D$ for
$|\zeta|>1$ since
\[
 |\zeta-\rho_sE_s|^2-|\rho_s\zeta-E_s|^2=(1-\rho_s^2)(|\zeta|^2-1).
\]
Thus the displayed map is univalent on $\mathbb D^*$. Solving
$f_{-s}(Z_s)=z$ gives
\begin{equation}\label{round:arcinverse}
 Z_s(z)=\frac{z+E_s+\Delta_s(z)}{2\rho_s},\qquad
 \Delta_s(z)=z(1-1/z)^{1/2}(1-E_s^2/z)^{1/2},
\end{equation}
with the square roots normalized at infinity. Write $\xi_s=e^{3i\vartheta_s}$.
For $s>0$, differentiation yields
\[
 \dot E_s=2iE_s\cot\vartheta_s,\qquad
 \dot\Delta_s=-(z-1)E_s\dot E_s/\Delta_s,\qquad
 \dot Z_s=Z_s\frac{Z_s+\xi_s}{Z_s-\xi_s}.
\]
At $s=0$ we have $E_0=1$ and $\Delta_0(z)=z-1$, so
\eqref{round:arcinverse} gives $Z_0(z)=z$.
As $s\to\infty$, $E_s\to-1$ and $\Delta_s(z)\to z-1$, whence
$F_*(z)=\lim_{s\to\infty}e^{-s}Z_s(z)=z-1$.

For $h\in H$, let $D_0$ denote differentiation along $B^\varepsilon$
at $\varepsilon=0$, as in \eqref{intro:deterministic-variation}.
Put $j_s[h]=D_0Y_s[h]$, $\delta\Lambda_s[h]=D_0\Lambda_s[h]$.
Since $f^\varepsilon=1+F_*(\,\cdot\,;B^\varepsilon)$,
$D_0F_*[h]=D_0f[h]$.
Appendix~\ref{round:appendix} contains the proofs of
Lemmas~\ref{round:lem:differential}, \ref{round:lem:controls}
and~\ref{round:lem:orthogonal}.

\begin{lemma}\label{round:lem:differential}
For $s>0$,
\begin{align}
 j_s[h]&=\sqrt\kappa\int_0^s
             \frac{\tan\vartheta_r}{\tan\vartheta_s}h_r\,dr,
       \label{round:linear-angle}\\
 \delta\Lambda_s[h]&=\tfrac32j_s[h]
                      -\tfrac{\sqrt\kappa}{2}\int_0^sh_r\,dr.
       \label{round:linear-phase}
\end{align}
For $R>1$, $\sup_{|z|=R}|D_0F_*(z)[h]|\le C_R\|h\|_H$.
\end{lemma}

\subsection{The coefficient differentials}
Write $[z^j]$ for the Laurent coefficient of degree $j$.
The mode $z^{1-m}$ contributes
\[
 [z^{-m-2}]\partial_z^3D_0F_*(z)[h]=-(m^3-m)D_0b_{m-1}[h],
 \qquad m\ge2 .
\]
Write $(x)_0=1$ and $(x)_k=\prod_{j=0}^{k-1}(x+j)$.
For integers $N\ge0$ define
\begin{equation}\label{round:PN}
 p_N(z)=\sum_{k=0}^N
       \frac{(3/2)_{N-k}(5/2)_k}{(N-k)!\,k!}z^k.
\end{equation}
Up to normalization these are the circular Jacobi polynomials for
the weight $|1-z|^3$ on $S^1$ \cite[Example~9.7.4]{Golinskii}.
For $m\ge2$ put
\begin{equation}\label{round:Tm}
 T_m(s)=-4i e^{5i\vartheta_s}
       \sin\vartheta_s\cos^2\vartheta_s\,
                              p_{m-2}(e^{4i\vartheta_s}).
\end{equation}
Thus $T_m(s)=O_m(\sqrt{s})$ at zero and $O_m(e^{-2s})$ at infinity.

\begin{lemma}\label{round:lem:controls}
For $m\ge2$ and $h\in H$,
\begin{equation}\label{round:mode-response}
 D_0b_{m-1}[h]=-\frac{3i\sqrt\kappa}{2(m^3-m)}
                     \int_0^\infty T_m(s)h_s\,ds .
\end{equation}
Moreover,
\[
 \lim_{\rho\downarrow0}D_0F_*(1+\rho)[h]=0
 \qquad\bigl(h\in C_c^\infty((0,\infty);\mathbb R)\bigr).
\]
\end{lemma}

To recover a control from its coefficient variations we need completeness
as well as orthogonality. Write $\delta_{mn}=\mathbf1_{\{m=n\}}$.

\begin{lemma}\label{round:lem:orthogonal}
For $m,n\ge2$,
\begin{align}
 \int_0^\infty T_m\overline{T_n}\,ds
       &=\frac29(m^3-m)\delta_{mn},\label{round:Tinner}\\
 \int_0^\infty T_mT_n\,ds&=0.\label{round:Tbilinear}
\end{align}
Moreover,
\[
 \overline{\operatorname{span}_{\mathbb R}
 \{\operatorname{Re}T_m,\operatorname{Im}T_m:m\ge2\}}^{\,H}=H.
\]
\end{lemma}

\subsection{Proof of Theorem~\ref{round:thm:source}}

For each mode $m\ge2$ put
\[
 h_{m,\mathrm R}=\frac6{\sqrt\kappa}\operatorname{Im}T_m,\qquad
 h_{m,\mathrm I}=\frac6{\sqrt\kappa}\operatorname{Re}T_m,\qquad
 N_m=\frac4\kappa(m^3-m).
\]
Lemma~\ref{round:lem:orthogonal} makes
$(N_m^{-1/2}h_{m,\mathrm R},N_m^{-1/2}h_{m,\mathrm I})_{m\ge2}$
a real orthonormal basis of $H$. By \eqref{round:mode-response},
\[
 D_0 b_{m-1}[h]=N_m^{-1}
 \left(\langle h,h_{m,\mathrm R}\rangle_H
             -i\langle h,h_{m,\mathrm I}\rangle_H\right).
\]
Set $d_m(h)=D_0b_{m-1}[h]$. For $a_m=x_m+iy_m$, expansion
in this basis and Parseval's identity give
\[
 \begin{aligned}
 d_m(h)=\overline{a_m}\ (m\ge2)
 &\quad\Longleftrightarrow\quad
 h=\sum_{m\ge2}(x_m h_{m,\mathrm R}+y_m h_{m,\mathrm I})\quad\text{in }H,\\
 \|h\|_H^2&=\sum_{m\ge2} N_m|d_m(h)|^2 .
 \end{aligned}
\]
The squared norm of the partial sum through $m=M$ is
$\sum_{m=2}^M N_m|a_m|^2$. This proves \eqref{round:energycondition},
uniqueness and the norm identity in \eqref{round:sourceenergy}. In particular,
\begin{equation}\label{round:exactcontrols}
 h_u=\frac6{\sqrt\kappa}\lim_{M\to\infty}
         \operatorname{Im}\sum_{m=2}^M a_m T_m
         \quad\text{in }H .
\end{equation}

Since
$2/(m^3-m)=1/(m(m-1))-1/(m(m+1))$, Cauchy--Schwarz yields
\[
 \sum_{m\ge2}|d_m(h)|
 \le\left(\sum_{m\ge2}N_m^{-1}\right)^{1/2}
    \left(\sum_{m\ge2}N_m|d_m(h)|^2\right)^{1/2}
 =\frac{\sqrt\kappa}{4}\|h\|_H .
\]
For compactly supported smooth $h$ this permits the radial limit in
Lemma~\ref{round:lem:controls},
\[
 D_0b_0[h]+\sum_{m\ge2}d_m(h)
      =\lim_{\rho\downarrow0}D_0F_*(1+\rho)[h]=0 .
\]
For $R>1$, Cauchy's formula and
Lemma~\ref{round:lem:differential} give
\[
 D_0b_0[h]=\frac1{2\pi i}\oint_{|z|=R}
             \frac{D_0F_*(z)[h]}{z}\,dz,\qquad
 |D_0b_0[h]|\le C_R\|h\|_H.
\]
By density of $C_c^\infty((0,\infty);\mathbb R)$ in $H$,
$D_0b_0[h]=-\sum_{m\ge2}d_m(h)$ for all $h\in H$. In particular,
$D_0b_0[h_u]=-\sum_{m\ge2}\overline{a_m}$.\qed

\section{Variations of the projective action}\label{mixed:sec}

We first relate the circular control of Theorem~\ref{round:thm:source}
to the driving drift for polynomial fields. We then compute the first
and mixed variations of the action on an arbitrary bounded Jordan loop.

\subsection{Exterior coordinates and the driving drift}\label{Bcollar:sec}

Fix a traversal of $\Gamma$ rooted at $a$. Put $\ell=\ell(\Gamma)$,
$K_\ell=K=K_\Gamma$, $f_\ell=f=f_\Gamma$ and $g=f^{-1}$.
Let $U$ be a bounded domain containing $K$ and give the space
$H^\infty(U)$ of bounded holomorphic functions the supremum norm.
For $v\in H^\infty(U)$ and $t\le\ell$ write
\[
 V_{v,t,j}=[\zeta^j]\frac{v(f_t(\zeta))}{f_t'(\zeta)},\qquad
 u_{v,t}=\left.\partial_s k_t^{\mathrm{id}+sv}\right|_0,\qquad
 V_{v,j}=V_{v,\ell,j}.
\]
For $R>1$ close enough to one, the closed region $K(R)$ bounded by
the counterclockwise contour $C=f(RS^1)$ lies in $U$. Put
\[
 I_\Gamma(v)=\frac{1}{2\pi i}\oint_C Sg(z)v(z)\,dz,\qquad
 T=\mathrm{id}+h,\qquad v_T=v\circ T^{-1}
\]
for $h$ small in $H^\infty(U)$, taking the inverse near $T(K)$.
The first two lemmas are proved in
Appendix~\ref{app:collar-estimates}.

\begin{lemma}\label{Bcollar:lem:terminal}
On a neighborhood of $h=0$ the maps
\[
 h\longmapsto g_{T\Gamma}\circ T\circ f\in C^3(\overline{A'}),
 \qquad (h,v)\longmapsto I_{T\Gamma}(v_T)\in\mathbb C
\]
are real analytic for some annulus $A'$ about $S^1$.
For $t\le\ell$,
\begin{equation}\label{resp:finiteFourier}
 u_{v,t}(x)=\operatorname{Im}V_{v,t,1}
      +2\sum_{m\ge1}\operatorname{Im}(V_{v,t,m+1}e^{imx}).
\end{equation}
\end{lemma}

For $f(z)=z$ and $v(z)=\sum_{m\ge2}a_m z^{m+1}$ polynomial,
the angular velocity is $u$ in \eqref{round:welding}. Differentiating
$f_{\phi_s(S^1)}\circ(g_{\phi_s(S^1)}\circ\phi_s)=\phi_s$ on the collar,
with $\phi_s=\mathrm{id}+sv$, gives
\begin{equation}\label{bridge:exterior-var}
 \left.\partial_s f_{\phi_s(S^1)}(z)\right|_0
 =\sum_{m\ge2}\overline{a_m} z^{1-m}.
\end{equation}
Thus $D_0f[h_u]$ differs from this variation by the translation
$D_0b_0[h_u]$ fixing the root.

Choose $R_0>1$ with $K(R_0)\Subset U$. For a controlled step
$T=\mathrm{id}+h$ choose $R_0$ small enough that its cutoff $\chi$ is one
near $K(R_0)$. Put $T_s=\mathrm{id}+sh$, $k_t^s=k_t^{T_s}$ for
$0\le s\le1$, with $k_t^0(x)=x$.

\begin{lemma}\label{Bcollar:lem:bounds}
For $1<R<R_0$, $j\ge2$ and $t\le\ell$,
\begin{equation}\label{collar:coefficient}
 |V_{v,t,j}|\le C_R e^t R^{-j}\|v\|_{H^\infty(U)} .
\end{equation}
Along $(T_s)$,
\begin{equation}\label{collar:projective-decay}
 \sup_{0\le s\le1}\left(\|S_{\rm pr}(k_t^s)\|_\infty+
             \|\partial_s S_{\rm pr}(k_t^s)\|_\infty\right)\le C_he^t .
\end{equation}
\end{lemma}

The infinitesimal operator in \eqref{intro:projective-schwarzian} is
$\mathcal P=\partial_x^3+\partial_x$. For a smooth periodic $u$,
$0<X<2\pi$, put
\begin{equation}\label{resp:Boperator}
 \mathcal B_Xu(\lambda)=u''(\lambda)+
 \frac{u(\lambda)-u(\lambda-X)-u'(\lambda)\sin X}{1-\cos X}.
\end{equation}
For $t_0\in\mathbb R$ let $\mathbb E_{a,t_0}$ denote expectation under
$\mu_a^{1,\mathrm{or}}$ normalized on $\{\ell>t_0\}$ by \eqref{src:alive-mass}.
For bounded measurable $F$, $s>0$ and $t\ge t_0$, on $\{t<\ell\}$
equations \eqref{src:prefix-density} and \eqref{src:killed-kernel} give
\[
 \mathbb E_{a,t_0}\big[\mathbf1_{\{t+s<\ell\}}F(X_{t+s})\mid\mathcal F_t\big]
 =e^{-\alpha s}\frac{P_s(h_\kappa F)(X_t)}{h_\kappa(X_t)}
 =P_s^-F(X_t).
\]
With $r_\kappa=\kappa/2-3$, the generator \eqref{src:killed-generator}
and $dq_t=-\cot(X_t/2)\,dt$ give, for $t_0\le t<\ell$,
\begin{equation}\label{resp:killedlambda}
 d\lambda_t=\sqrt\kappa\,dW_t^-+r_\kappa\cot(X_t/2)\,dt ,
\end{equation}
where $W^-$ is an $(\mathcal F_t)$-Brownian motion up to $\ell$,
started at zero at $t_0$.
For polynomial $v$ define
\begin{equation}\label{resp:thetav}
 \theta_{v,t}=\frac{r_\kappa}{\sqrt\kappa}
                  \mathcal B_{X_t}u_{v,t}(\lambda_t),\qquad
 c_\kappa=\frac{(6-\kappa)(3\kappa-8)}{2\kappa}.
\end{equation}
Appendix~\ref{app:drift} identifies $\theta_{v,t}$ as the drift variation
in the original clock. For $v$ as in \eqref{bridge:exterior-var}, we use
the continuous representative of $h_u$ given by the finite sum in
\eqref{round:exactcontrols}. Fix $\ell_-<\ell_+$.

\begin{lemma}\label{resp:lem:bridge}
For $1\le p<\infty$, in $L^p(\mathbf1_{\{\ell_-\le\ell\le\ell_+\}}\mu_a^{1,\mathrm{or}})$,
\begin{equation}\label{resp:bridge-score}
 \lim_{t_0\to-\infty}\int_{t_0}^{\ell}\theta_{v,t}\,dW_t^-
 =\frac{c_\kappa}{6}\int_{-\infty}^{\ell}
                           \mathcal P u_{v,t}(\lambda_t)\,dt .
\end{equation}
For the polynomial fields in \eqref{bridge:exterior-var} and
the circular arcs \eqref{round:arcmap},
\begin{equation}\label{round:bridge-kernel}
 \left.\theta_{v,-s}\right|_{B=0}=\frac{r_\kappa}{3}\,h_u(s),
 \qquad s>0.
\end{equation}
\end{lemma}

\subsection{The action and the loop measure}

Let $\phi,\psi$ be controlled steps at $K$ and $\phi(K)$, respectively.
Use \eqref{mixed:A} also for finite compositions of controlled steps.
Write
$\widehat t=\ell_\phi(t)$ and $\lambda^\phi_{\widehat t}$ for
the image time and driving angle.

\begin{proposition}\label{mixed:prop:cocycle}
The integral \eqref{mixed:A} converges absolutely, is independent of
the root and orientation, and satisfies
\begin{equation}\label{mixed:cocycle}
 \mathcal A_\Gamma(\psi\circ\phi)
 =\mathcal A_\Gamma(\phi)+\mathcal A_{\phi\Gamma}(\psi).
\end{equation}
For $v$ holomorphic near $K$,
\begin{equation}\label{mixed:first}
 d\mathcal A_\Gamma(\mathrm{id})[v]
 =-4\int_{-\infty}^{\ell}\mathcal Pu_{v,t}(\lambda_t)\,dt
 =4\operatorname{Re}I_\Gamma(v).
\end{equation}
\end{proposition}

\begin{proof}
By \eqref{collar:projective-decay} the absolute integral for one step
is bounded by $4C_h e^\ell$. The change of clock
\cite[(3.8)--(3.9)]{ZhanLoop} gives
\[
 k_t^{\psi\circ\phi}=k_{\widehat t}^{\psi}\circ k_t^\phi,\qquad
 \lambda^\phi_{\widehat t}=k_t^\phi(\lambda_t),\qquad
 d\widehat t=((k_t^\phi)'(\lambda_t))^2\,dt.
\]
The chain rule
$S_{\rm pr}(k\circ l)=S_{\rm pr}(l)+(S_{\rm pr}(k)\circ l)(l')^2$
gives absolute convergence for the composition and \eqref{mixed:cocycle}
by the change of variable $t\mapsto\widehat t$.

Shrink $U$ so that $v\in H^\infty(U)$ and take $C=f(RS^1)$ with
$1<R<R_0$. With $\xi=e^{i\lambda_t}$ and $g_t=f_t^{-1}$ set
$I_t(v)=(2\pi i)^{-1}\oint_C Sg_t\,v\,dz$. The Loewner equation gives
\[
 \partial_tg_t=-g_t\frac{g_t+\xi}{g_t-\xi},\qquad
 \partial_tSg_t=\frac{12\xi^2(g_t')^2}{(g_t-\xi)^4}.
\]
On the annulus between $S^1$ and $g_t(C)$ the function $v\circ f_t$
is holomorphic. Substituting $w=g_t(z)$ and taking a circle
$|w|=r>1$ inside $g_t(C)$ gives
\begin{equation}\label{resp:contour-score}
 \begin{aligned}
 \partial_tI_t(v)
 &=\frac{12\xi^2}{2\pi i}\oint_{|w|=r}
      \frac{v(f_t(w))}{f_t'(w)(w-\xi)^4}\,dw\\
 &=2\sum_{m\ge2}(m^3-m)V_{v,t,m+1}\xi^m,\qquad
 \operatorname{Re}\partial_tI_t(v)=-\mathcal Pu_{v,t}(\lambda_t).
 \end{aligned}
\end{equation}
Here we used \eqref{resp:finiteFourier} and
$\mathcal Pe^{imx}=-i(m^3-m)e^{imx}$.
Lemma~\ref{src:lem:exterior-bounds} gives
$f_t(w)=a+e^t(w+O(1))$ for $|w|\ge2$. Since $f_t(2S^1)$ shrinks to $a$,
substitution of $w=g_t(z)$ and kernel convergence at closing give
\[
 a+e^tg_t(z)=z+O(e^t)\quad(t\to-\infty),\qquad
 g_t(z)\longrightarrow g(z)\quad(t\uparrow\ell)
\]
locally uniformly near $C$. By Cauchy's formula, $I_t(v)$ tends to
$0$ and $I_\Gamma(v)$, respectively. By \eqref{collar:coefficient},
\[
 \int_{-\infty}^{\ell}\sum_{m\ge2}m^3|V_{v,t,m+1}|\,dt
 \le C_R\|v\|_\infty e^\ell\sum_{m\ge2}m^3R^{-m-1}<\infty .
\]

For $T_s$ put $v_s=h\circ T_s^{-1}$ and $t_s=\ell_{T_s}(t)$.
The bound \eqref{collar:projective-decay} permits differentiation
under the integral. Use \eqref{collar:angular-derivatives} and
$dt_s=((k_t^s)'(\lambda_t))^2dt$, then \eqref{resp:contour-score}
on the image traversal, to obtain
\[
 \frac d{ds}\mathcal A_\Gamma(T_s)
 =-4\int_{-\infty}^{\ell_{T_s}(\ell)}
       \mathcal P u_{v_s,t_s}(k_t^s(\lambda_t))\,dt_s
 =4\operatorname{Re}I_{T_s\Gamma}(v_s).
\]
At $s=0$ take $h=\varepsilon v$ and divide by $\varepsilon$ to get
\eqref{mixed:first}. Integration gives
\begin{equation}\label{germ:variation-integral}
 \mathcal A_\Gamma(T)=4\operatorname{Re}
                 \int_0^1 I_{T_s\Gamma}(h\circ T_s^{-1})\,ds .
\end{equation}
The right side depends only on the trace. The cocycle identity
extends this independence to finite compositions.
\end{proof}

We now compare the action with the change of loop measure. Let
$F=\mathrm{id}+\chi h$ and choose a bounded simply connected domain
$U_0\supset K$ with $\chi=1$ near $\overline{U_0}$. With $\Lambda^*$
as in \cite[(2.1)]{CarfagniniWang}, set for compact nonpolar $E\subset U_0$
\[
 m_{U_0}(E)=\Lambda^*(E,U_0^c),\qquad
 \Delta(E)=m_{U_0}(E)-m_{T(U_0)}(TE).
\]
For $r<t<\ell$ let $\mu^{\rm loop}_{K_r^c}$ be Brownian loop measure in
$K_r^c=\widehat{\mathbb C}\setminus K_r$. By restriction
\cite[Lemma~2.1]{CarfagniniWang}, sending $a$ to infinity,
\begin{equation}\label{mixed:increment}
 m_{U_0}(K_t)-m_{U_0}(K_r)
 =\mu^{\rm loop}_{K_r^c}\{\omega:\omega\cap K_t\ne\varnothing,\
                                  \omega\cap U_0^c\ne\varnothing\}.
\end{equation}
For $r\le s\le t$ put $p_s=1/g_s$, $p_s^T=1/g_s^T$ and
$\widehat k_s=p_s^T\circ F\circ p_s^{-1}$. In the disk the chain
$p_r\circ p_s^{-1}$ has derivative $e^{r-s}$ at zero, driving point
$e^{-i\lambda_s}$ and locally connected slit boundaries.
The hull $p_r(K_t\setminus K_r)$ lies in the collar
$p_r(U_0\setminus K_r)$ on which the disk diffeomorphism $\widehat k_r$
is conformal. The image chain has maps $p_r^T\circ(p_s^T)^{-1}$,
so its coordinate change at time $s$ is $\widehat k_s$.
Since $\widehat k_s(e^{-ix})=e^{-ik_s^T(x)}$, the chain rule gives
\[
 e^{-2ix}(S\widehat k_s)(e^{-ix})=-S_{\rm pr}(k_s^T)(x).
\]
Apply the disk distortion formula \cite[Section~5.2, Theorem~5.5]{LVWW}
to \eqref{mixed:increment} and its image under the change of domains.
Then
\[
 \Delta(K_t)-\Delta(K_r)
 =\tfrac13\int_r^t e^{-2i\lambda_s}(S\widehat k_s)(e^{-i\lambda_s})\,ds
 =-\tfrac13\int_r^t S_{\rm pr}(k_s^T)(\lambda_s)\,ds .
\]
Every loop hitting $K$ and $U_0^c$ crosses $\Gamma$, so
$m_{U_0}(K)=m_{U_0}(\Gamma)$, and likewise for the image.
Since $\bigcup_{t<\ell}K_t=\Gamma$, monotone convergence in
\eqref{mixed:increment} gives $\Delta(K_t)\to\Delta(\Gamma)$ as $t\uparrow\ell$.
At the other end, write $W(E_1,E_2)$ for Werner's mass of loops
hitting both sets. By \cite[Lemma~2.4 and Theorem~2.5 with its remark]{CarfagniniWang},
\[
 \Delta(K_r)=W(K_r,U_0^c)-W(TK_r,T(U_0)^c)\longrightarrow0
 \quad(r\to-\infty),
\]
since $K_r\downarrow\{a\}$. Hence $\mathcal A_\Gamma(T)=12\Delta(\Gamma)$.

Write $\mu|_{U_0}$ for the restriction to loops in $U_0$. Conformal
restriction \cite[(2.3)]{CarfagniniWang}, \cite[Lemma~2.2]{GQW} yields
\begin{equation}\label{mixed:law}
 \log\frac{dT_*(\mu|_{U_0})}{d(\mu|_{T(U_0)})}(T\Gamma)
 =-\tfrac{c_\kappa}{2}\Delta(\Gamma)
 =-\tfrac{c_\kappa}{24}\mathcal A_\Gamma(T).
\end{equation}
For $T_\varepsilon=\mathrm{id}+\varepsilon v$ with polynomial $v$,
use this version at a fixed target $\Gamma\subset U_0$. Since
$\mathcal A_{T_\varepsilon^{-1}\Gamma}(T_\varepsilon)
=-\mathcal A_\Gamma(T_\varepsilon^{-1})$,
\[
 \left.\partial_\varepsilon\log
 \frac{d(T_\varepsilon)_*(\mu|_{U_0})}{d(\mu|_{T_\varepsilon(U_0)})}(\Gamma)
 \right|_0
 =-\frac{c_\kappa}{6}\operatorname{Re}I_\Gamma(v)
 =\int_{-\infty}^{\ell}\theta_{v,t}\,dW_t^- .
\]
The last equality holds on rooted traversals in the sense of
\eqref{resp:bridge-score}. At $\kappa=8/3$ the density is one.

For the first variation of $m_{U_0}$, \cite[Proposition~3.1]{GQW}
passes from Weil--Petersson quasicircles to Jordan curves by approximation.
For finite Loewner energy $I^L$,
\cite[Theorem~2.3]{GQW} and \cite[Theorem~4.1]{WangRestriction} give
$\mathcal A_\Gamma(T)=I^L(T\Gamma)-I^L(\Gamma)$.
See also \cite[Theorem~1.4]{SungWang} for the energy variation and
\cite[Lemma~6.11]{FanCM} for the relative determinant under analytic
changes of a Jordan welding.

\subsection{Proof of Theorem~\ref{mixed:thm:variation}}

We compute the mixed derivative from \eqref{germ:variation-integral}.
At $\tau_0$ put $\widetilde\phi_\tau=\phi_{\tau_0+\tau}\circ\phi_{\tau_0}^{-1}$.
Choose a relatively compact common domain $U$ around $\phi_{\tau_0}(K)$
and $\chi\in C_c^\infty(U)$ equal to one near that filling.
Holomorphic dependence and Cauchy's estimate give
\[
 \|\widetilde\phi_\tau-\mathrm{id}\|_{H^\infty(U)}
 +\|D_{\mathbb R}(\chi(\widetilde\phi_\tau-\mathrm{id}))\|_\infty
 \longrightarrow0.
\]
For small $\tau$ set $h_\tau=\widetilde\phi_\tau-\mathrm{id}$ and
$T_s=\mathrm{id}+sh_\tau$. By \eqref{mixed:cocycle} and
\eqref{germ:variation-integral},
\[
 \mathcal A(\tau_0+\tau)-\mathcal A(\tau_0)
 =\mathcal A_{\Gamma_{\tau_0}}(\widetilde\phi_\tau)
 =4\operatorname{Re}\int_0^1 I_{T_s\Gamma_{\tau_0}}(h_\tau\circ T_s^{-1})\,ds .
\]
The map $\tau\mapsto h_\tau$ is holomorphic into $H^\infty(U)$.
Lemma~\ref{Bcollar:lem:terminal} applied to $(sh_\tau,h_\tau)$
gives smooth dependence of the integrand on $\tau$ uniformly for
$0\le s\le1$. Thus $\mathcal A$ is smooth. Replacing the family by
$\widetilde\phi_\tau$ reduces the calculation to $\tau_0=0$ and
$\phi_0=\mathrm{id}$. Put
\[
 f_\tau=f_{\Gamma_\tau},\quad g_\tau=f_\tau^{-1},\quad
 \psi_\tau=g_\tau\circ\phi_\tau\circ f .
\]
By Lemma~\ref{Bcollar:lem:terminal}, $\psi_\tau$ depends smoothly on
$\tau$ in $C^3$ on a common annulus. Choose $1<R<R'<R_0$ in this
annulus with $K(R')\Subset U$ and orient $C=f(RS^1)$ counterclockwise.
For a holomorphic field $v$ near $K_{\Gamma_\tau}$, \eqref{mixed:first} gives
\[
 \frac12\big(d\mathcal A_{\Gamma_\tau}(\mathrm{id})[v]
       -i\,d\mathcal A_{\Gamma_\tau}(\mathrm{id})[iv]\big)
       =2I_{\Gamma_\tau}(v).
\]
Using \eqref{mixed:cocycle} and substituting $w=\phi_\tau(z)$ yields
\begin{equation}\label{mixed:stress-pullback}
 \partial_{\tau_i}\mathcal A(\tau)
 =2 I_{\Gamma_\tau}(v_i)
 =\frac{2}{2\pi i}\oint_C
      (Sg_\tau\circ\phi_\tau)\phi_\tau'\,\partial_{\tau_i}\phi_\tau\,dz .
\end{equation}
Both $\phi_\tau'$ and $\partial_{\tau_i}\phi_\tau$ are holomorphic
in $\tau$. At $\tau=0$, put $v_j=\partial_{\tau_j}\phi_\tau|_0$.
Let $\delta_v\psi$ denote the variation of the terminal boundary map
along $\mathrm{id}+sv$. At closing,
\[
 \delta_v\psi(e^{ix})=ie^{ix}u_{v,\ell}(x),\qquad
 V_{v,m}=V_{v,\ell,m}.
\]
Thus, on $|\zeta|=1$,
\[
 \delta_v\psi(\zeta)=i(\operatorname{Im}V_{v,1})\zeta
 +\sum_{m\ge1}\left(V_{v,m+1}\zeta^{m+1}
                 -\overline{V_{v,m+1}}\zeta^{1-m}\right).
\]
The bound \eqref{collar:coefficient} at $R'$ gives holomorphic
continuation of this series and its first three derivatives to $|\zeta|=R$.
Using $V_{iv_j,m}=iV_{v_j,m}$ and
$\partial_{\bar\tau_j}=(\delta_{v_j}+i\delta_{iv_j})/2$ gives
\begin{equation}\label{mixed:reflection}
 \begin{aligned}
 \left.\partial_{\bar\tau_j}\psi_\tau(\zeta)\right|_0
    &=-\tfrac12\overline{V_{v_j,1}}\zeta
                  -\sum_{n\ge1}\overline{V_{v_j,n+1}}\zeta^{1-n},\\
 \left.\partial_{\bar\tau_j}\psi_\tau'''(\zeta)\right|_0&=\sum_{n\ge2}(n^3-n)\overline{V_{v_j,n+1}}\zeta^{-n-2}.
 \end{aligned}
\end{equation}
The Schwarzian chain rule applied to
$g_\tau\circ\phi_\tau=\psi_\tau\circ g$ gives
\[
 (Sg_\tau\circ\phi_\tau)(\phi_\tau')^2+S\phi_\tau
       =(S\psi_\tau\circ g)(g')^2+Sg.
\]
Since $\phi_\tau$ is holomorphic in $\tau$, $\psi_0=\mathrm{id}$
and $DS_{\mathrm{id}}[h]=h'''$, this gives
\[
 \left.\partial_{\bar\tau_j}(Sg_\tau\circ\phi_\tau)\right|_0
 =\left.\partial_{\bar\tau_j}(\psi_\tau'''\circ g)\right|_0(g')^2.
\]
Differentiating \eqref{mixed:stress-pullback} and substituting
$z=f(\zeta)$, we use $(g'\circ f)^2(f')^2=1$ to obtain
\begin{equation}\label{mixed:contour}
 \partial_{\bar\tau_j}\partial_{\tau_i}\mathcal A(0)
  =\frac{2}{2\pi i}\oint_{|\zeta|=R}
          \left.\partial_{\bar\tau_j}\psi_\tau'''(\zeta)\right|_0
                                      V_{v_i}(\zeta)\,d\zeta.
\end{equation}

Insert \eqref{mixed:reflection} into \eqref{mixed:contour}.
The coefficient of $\zeta^{-1}$ in the integrand is
$\sum_{n\ge2}(n^3-n)V_{v_i,n+1}\overline{V_{v_j,n+1}}$,
with absolute convergence by \eqref{collar:coefficient} at $R'>R$.
This gives \eqref{mixed:hess} at zero. Applying the calculation to
$\widetilde\phi_\tau$ and using \eqref{mixed:cocycle} gives the
formula at $\tau_0$.

For the kernel, work at any image loop and again denote it by $\Gamma$.
Suppose $V_{v,j}=0$ for $j\ge3$.
The Laurent series $\sum_{j\le2}V_{v,j}\zeta^j$ therefore continues
$V_v$ from its annulus to $1<|\zeta|<\infty$ and has at most quadratic
growth at infinity. Consequently $(f'V_v)\circ g$ is holomorphic on
$\mathbb C\setminus K$ and agrees with $v$ on an exterior collar.
They give an entire field $\widehat v$ satisfying
\[
 |\widehat v(z)|\le C(1+|z|^2),\qquad
 |\widehat v'''(z)|\le\frac{6}{R^3}
               \max_{|w-z|=R}|\widehat v(w)|\xrightarrow{R\to\infty}0 .
\]
Thus $\widehat v'''=0$, so $v\in\mathfrak p$. Conversely, for
$v\in\mathfrak p$, $v(f)/f'=O(|\zeta|^2)$ at infinity. Its Laurent
coefficients of degree $j\ge3$ vanish.\qed

\appendix

\section{Malliavin calculus on loops}\label{app:source}

\subsection{Exterior coordinates}\label{app:source-coordinates}

\begin{proof}[Proof of Lemma~\ref{src:coefficient-space}]
For $\varphi\in C(S^1;\mathbb C)$ with $\widehat\varphi(1)>0$ real and
$\widehat\varphi(j)=0$ for $j>1$, put
\[
 f_\varphi(z)=\sum_{j\le1}\widehat\varphi(j)z^j,\qquad
 f_\varphi(r\,\cdot)\longrightarrow\varphi
      \quad\text{uniformly on }S^1\quad(r\downarrow1)
\]
by Abel summation. Require injectivity of $\varphi$ on $S^1$ and of
$f_\varphi$ on every annulus $1+1/N\le|z|\le N$, $N\ge2$.
These conditions define a measurable subset $E$ of $C(S^1;\mathbb C)$.
Indeed $\varphi\mapsto f_\varphi$ is continuous on each annulus, and
for continuous maps on a compact metric space $(K,d_K)$,
\begin{equation}\label{src:injectivity-test}
 g\text{ injective}\ \Longleftrightarrow\
 \inf_{d_K(z,w)\ge1/n}|g(z)-g(w)|>0\quad(n\ge1),
 \qquad\inf\varnothing=\infty .
\end{equation}
For $\varphi\in E$, continuity up to $S^1$ and continuity of the
inverse on the image give
\[
 \partial f_\varphi(\mathbb D^*)=\varphi(S^1),\qquad
 f_\varphi(\mathbb D^*)=\widehat{\mathbb C}\setminus K_{\varphi(S^1)} .
\]
Conversely, the boundary values of $f_\Gamma$ lie in $E$ by
Carath\'eodory's theorem.
The maps
\[
 \varphi\mapsto\varphi(S^1),\qquad
 \varphi\mapsto
  \big(\log\widehat\varphi(1),\widehat\varphi(0),
                  (\widehat\varphi(-n)/\widehat\varphi(1))_{n\ge1}\big)
\]
are continuous injections on $E$, by uniqueness of the normalized map
and of Fourier coefficients. Both target spaces, the space of nonempty
compact sets with $d_{\rm H}$ and the coefficient product, are Polish.
Lusin--Souslin gives measurable images and inverses, hence the claim
for $\mathbf b$ and $f_\Gamma|_{S^1}$.

Continuity of $\operatorname{dist}(z,\Gamma)$ in $(z,\Gamma)$ gives
measurability of $L_n$ and $L$. For $(n+1)^{-1}\le r\le n^{-1}$,
\[
 \left(\frac n{n+1}\right)^{2-d}L_{n+1}
 \le r^{d-2}\!\int_{\mathbb C}\mathbf1_{\{\operatorname{dist}(z,\Gamma)<r\}}\,dA(z)
 \le\left(\frac{n+1}n\right)^{2-d}L_n .
\]
Thus the positive finite limit is the content of \cite[(2.6)]{ZhanLoop}.
\end{proof}

\begin{proof}[Proof of Lemma~\ref{src:lem:exterior-bounds}]
For $R>1$, the area enclosed by $G(RS^1)$ is
\[
 \frac1{2i}\oint_{|z|=R}\overline{G(z)}G'(z)\,dz
       =\pi\Big(R^2-\sum_{n\ge1}n|c_n|^2R^{-2n}\Big)\ge0.
\]
Let $R\downarrow1$. Cauchy--Schwarz gives
\[
 |G'(z)-1|
 \le\Big(\sum_{n\ge1}n|c_n|^2\Big)^{1/2}
     \Big(\sum_{n\ge1}n|z|^{-2n-2}\Big)^{1/2}
 \le (|z|^2-1)^{-1}.
\]
For $w_0\in K$, the univalent map $g_{w_0}(\zeta)=1/(G(1/\zeta)-w_0)$
has a simple zero at $0$. Hence $h_{w_0}(\zeta)=\sqrt{g_{w_0}(\zeta^2)}$,
normalized by $h_{w_0}'(0)=1$, is odd and univalent.
The corresponding normalized exterior map has expansion
\[
 \frac1{h_{w_0}(1/z)}
 =z+\frac12(c_0-w_0)z^{-1}+O(z^{-3}).
\]
The area bound for $1/h_{w_0}(1/z)$ gives $|c_0-w_0|\le2$.
Thus $cK\subset\overline B(b_0,2c)$, and $\operatorname{cap}(cK)=c$
by the normalization of $cG$.
\end{proof}

\subsection{The angle diffusion}\label{app:angle-diffusion}

\begin{proof}[Proof of Lemma~\ref{src:angle-kernels}]
For $L_+$ the scale and speed densities $p,m$ satisfy, for $0<x<c<\pi$,
\[
 \begin{gathered}
 p(x)=\sin(x/2)^{-8/\kappa},\qquad m(x)=\frac{2}{\kappa p(x)},\\
 \int_0^c p(y)\,dy=\infty,\qquad m(x)\int_x^c p(y)\,dy=O(x)
 \quad(x\downarrow0).
 \end{gathered}
\]
Feller's boundary test and reflection give two entrance boundaries.
The smooth interior coefficients therefore give global strong solutions
for interior starts. Driven by the same $B$, they satisfy
\begin{align}
 \beta'(x)&=-\csc^2(x/2)\le-1,\label{src:dissipative}\\
 \partial_s|Y_s^x-Y_s^y|^2&\le-2|Y_s^x-Y_s^y|^2,\qquad
 |Y_s^x-Y_s^y|\le e^{-s}|x-y|.\label{src:initial-contraction}
\end{align}
For $x_n\to\eta\in\{0,2\pi\}$ the limit $Y=\lim_nY^{x_n}$ is locally
uniform and adapted. By the Feller extension it has the entrance law,
so $Y([\delta,s])\Subset(0,2\pi)$ almost surely for $0<\delta<s$.
Passing to the limit first on $[\delta,s]$ and then at $0$ gives
\[
 \int_\delta^s\beta(Y_u)\,du=Y_s-Y_\delta-\sqrt\kappa(B_s-B_\delta)
 \longrightarrow Y_s-\eta-\sqrt\kappa B_s .
\]
The drift has constant sign near zero, hence is absolutely integrable.
Applying \eqref{src:initial-contraction} from $\delta$ and letting
$\delta\downarrow0$ gives pathwise uniqueness.

For $b$ and $h_\kappa$ from the prefix law,
\begin{equation}\label{src:h-eigenfunction}
 \frac{h_\kappa'}{h_\kappa}=-\frac b2\cot(x/2),\qquad L_+h_\kappa=\alpha h_\kappa.
\end{equation}
Let $\mathbb P_x^\pm$ denote the laws with generators $L_\pm$ started
at $x\in(0,2\pi)$, and $\tau_n$ the first exit from $(1/n,2\pi-1/n)$.
The density $e^{-\alpha s}h_\kappa(X_s)/h_\kappa(x)$ stopped at $\tau_n$
is a bounded $\mathbb P_x^+$-martingale by \eqref{src:h-eigenfunction}.
For bounded $f\ge0$, Girsanov's theorem and monotone convergence give
\[
 \begin{aligned}
 P_s^-f(x)&=\lim_n\mathbb E_x^-[f(X_s);s<\tau_n]\\
 &=\lim_n\frac{e^{-\alpha s}}{h_\kappa(x)}
       \mathbb E_x^+[h_\kappa(X_s)f(X_s);s<\tau_n]
 =\frac{e^{-\alpha s}}{h_\kappa(x)}P_s(h_\kappa f)(x).
 \end{aligned}
\]
Here $\tau_n$ increases to the killing time under $\mathbb P_x^-$
and to infinity under $\mathbb P_x^+$. Equation \eqref{src:qsd} follows
from $h_\kappa\pi_+=4\pi_-/Z_\kappa$ and $\pi_+P_s=\pi_+$.

Under the change of variables $u=\cos(x/2)$, the measure $\pi_-$
becomes $du/2$ on $[-1,1]$, and the generator acts on polynomials $p_0$ as
\begin{equation}\label{src:jacobi-generator}
 L_+^{(u)}p_0(u)=\frac\kappa8(1-u^2)p_0''(u)
                    -\left(1+\frac\kappa8\right)up_0'(u).
\end{equation}
Integration by parts gives
\begin{equation}\label{src:rho-generator}
 \frac12\int_{-1}^1L_+^{(u)}p_0\,du
 =-\frac\alpha2\int_{-1}^1u p_0'(u)\,du
 =\frac\alpha2\left(\int_{-1}^1 p_0(u)\,du-p_0(-1)-p_0(1)\right).
\end{equation}
It\^o's formula for $u^j$, $1\le j\le n$, including entrance starts, gives
\[
 \partial_s P_s u^j=\tfrac\kappa8 j(j-1)P_s u^{j-2}
                    -j(1+\tfrac{\kappa j}{8})P_s u^j ,
\]
with the first term omitted for $j=1$. Thus $P_s=e^{sL_+^{(u)}}$ on
polynomials of degree at most $n$. Apply \eqref{src:rho-generator}
to $P_sf$, with $f(x)=p_0(\cos(x/2))$, to obtain
\[
 -\partial_s(e^{-\alpha s}\pi_-P_sf)
       =\alpha e^{-\alpha s}\bar\nu P_sf .
\]
Integrate over $s\ge0$ and use polynomial density on $[-1,1]$ to obtain
\eqref{src:resolvent}.
\end{proof}

\subsection{Wiener derivatives of the reverse flow}\label{app:source-differentiation}

\begin{proof}[Proof of Lemma~\ref{src:lem:entrance-differential}]
Fix $S>0$ and $0<x<2\pi$. Choose $0\le\chi_N\le1$ smooth, supported
in $(0,2\pi)$ and equal to one on $[N^{-1},2\pi-N^{-1}]$. Set
\[
 \beta_N(\pi)=0,\qquad
 \beta_N'=-1+\chi_N(\beta'+1)\le-1
\]
on $\mathbb R$, extending the product by zero. The globally Lipschitz
drift $\beta_N$ agrees with $\beta$ on the indicated interval.
For the solution $Y^{x,N}$ with drift $\beta_N$ and the same $B$, put
$W_s=Y_s^{x,N}-\pi-\sqrt\kappa B_s$ and
$M_S=\sqrt\kappa\sup_{s\le S}|B_s|$. Since $\dot W_s=\beta_N(Y_s^{x,N})$,
\[
 |W_s|>M_S\ \Longrightarrow\ W_s\dot W_s\le0,\qquad
 \sup_{s\le S}|Y_s^{x,N}-\pi|\le |x-\pi|+2M_S.
\]
By \cite[Theorem~2.2.1 and (2.41)]{Nualart}, for $0<t\le s\le S$,
\[
 D_tY_s^{x,N}=\sqrt\kappa+\int_t^s\beta_N'(Y_u^{x,N})D_tY_u^{x,N}\,du
              =\sqrt\kappa\,e^{\int_t^s\beta_N'(Y_u^{x,N})\,du}.
\]
Extending the kernel by zero for $t>s$ gives
\begin{equation}\label{src:kernel-domination}
 |D_tY_s^{x,N}|\le\sqrt\kappa e^{-(s-t)}\mathbf1_{\{t\le s\}}.
\end{equation}
Almost surely $Y^x([0,S])\Subset(0,2\pi)$, so for large $N$ pathwise
uniqueness gives $Y^{x,N}=Y^x$ on $[0,S]$. Define
\[
 K_s^x(t)=\sqrt\kappa\,e^{\int_t^s\beta'(Y_u^x)\,du}
       \quad(0<t\le s),\qquad K_s^x(t)=0\quad\text{otherwise},
\]
including $x=\eta$ at the entrance. By \eqref{src:initial-contraction}
$Y^x\to Y^\eta$ uniformly on $[0,S]$ as $x\to\eta$ along interior
starts. On $[t,s]$ with $t>0$ the limiting path stays in the interior.
Thus, by \eqref{src:kernel-domination} and dominated convergence,
\[
 (Y_s^{x,N},DY_s^{x,N})\xrightarrow[N\to\infty]{}
 (Y_s^x,K_s^x)\xrightarrow[x\to\eta]{}
 (Y_s^\eta,K_s^\eta)\quad\text{in }L^p(\mathbb P)\times L^p(\mathbb P;H).
\]
Closedness of $D$ and \eqref{src:reverse-driver} give
\eqref{src:DY}--\eqref{src:DLambda}. For \eqref{src:phase-bound} use
$\|DY_s\|_H^2\le\kappa\int_0^s e^{-2(s-t)}\,dt$ and $\|DB_s\|_H=\sqrt s$.
\end{proof}

\begin{proof}[Proof of Lemma~\ref{src:lem:finite-derivative}]
Fix $S>0$ and $r=|z|>1$. For $s_j\to s$ in $[0,S]$,
\eqref{src:DY}--\eqref{src:DLambda} give, on every entrance path,
\[
 D_tY_{s_j}\to D_tY_s\ (t\ne0,s),\qquad
 |D_tY_{s_j}|\le\sqrt\kappa\,\mathbf1_{[0,S]}(t),\qquad
 D\Lambda_{s_j}\to D\Lambda_s\ \text{in }H .
\]
Let $\Lambda^{(m)}$ be the linear interpolant on deterministic
partitions of vanishing mesh. Its Wiener derivative interpolates
$D\Lambda$ at the same nodes. By \eqref{src:phase-bound},
\[
 \sup_{s\le S}\big(|\Lambda_s^{(m)}-\Lambda_s|
    +\|D\Lambda_s^{(m)}-D\Lambda_s\|_H\big)
 \longrightarrow0\quad\text{a.s. and in }L^p(\mathbb P),
\]
with majorant $C_{\kappa,S}(1+\sup_{s\le S}|B_s|)$.

For the flow $Z^{(m)}$ driven by $e^{i\Lambda^{(m)}}$,
\eqref{src:radial-growth} and \eqref{src:map-tail} give
$r\le|Z_s^{(m)}|\le e^S(r+2r/(r-1))$ on $[0,S]$.
A smooth cutoff supported in $1<|w|<\infty$ and equal to one on this
annulus makes the field and its first derivatives bounded for all angles. The solution
depends smoothly on the nodal angles. With superscript $(m)$ denoting
evaluation along the interpolated flow, the chain rule yields
\[
 \begin{aligned}
 \partial_s DZ_s^{(m)}
   &=A_s^{(m)}DZ_s^{(m)}+C_s^{(m)}D\Lambda_s^{(m)},\qquad DZ_0^{(m)}=0,\\
 e^{-S}DZ_S^{(m)}
   &=\int_0^S e^{-s}C_s^{(m)}E_{S,s}^{(m)}D\Lambda_s^{(m)}\,ds .
 \end{aligned}
\]
By Gronwall's inequality,
\[
 \sup_{s\le S}|Z_s^{(m)}-Z_s|
 \le C_{S,r}\sup_{s\le S}|\Lambda_s^{(m)}-\Lambda_s|.
\]
The coefficients $C^{(m)}, E_{S,\cdot}^{(m)}$ converge uniformly almost
surely with deterministic bounds. Thus
\[
 e^{-S}(Z_S^{(m)},DZ_S^{(m)})\longrightarrow
 \left(F^S(z),\int_0^S e^{-s}C_sE_{S,s}D\Lambda_s\,ds\right)
\]
in $L^p(\mathbb P)$ for both components, the second with values in
$H\otimes_{\mathbb R}\mathbb C$. Closedness of $D$ gives
\eqref{src:finite-derivative}.

Write $Z_{s\to S}(w)$ for the flow
started at $w$ at time $s$, and put
$\Psi_{s,S}(w)=e^{-(S-s)}Z_{s\to S}(w)$. Differentiation in $w$ gives
the first identity below. Since $\Psi_{s,S}(w)=w+O(1)$ at infinity,
the area bound of Lemma~\ref{src:lem:exterior-bounds} also gives
\begin{equation}\label{src:tail-distortion}
 E_{S,s}=\Psi_{s,S}'(Z_s),\qquad
 |\Psi_{s,S}'(w)-1|\le (|w|^2-1)^{-1},\qquad
 |E_{S,s}|\le\frac{R_s^2}{R_s^2-1}.
\end{equation}
The exact radial equation \eqref{src:radial-growth} yields
\begin{equation}\label{src:linear-radial}
 |C_s|=\frac{2R_s\dot R_s}{R_s^2-1},\qquad
 |C_sE_{S,s}|\le\frac{2R_s^3\dot R_s}{(R_s^2-1)^2}.
\end{equation}
By \eqref{src:phase-bound},
$\sup_{s\ge0}e^{-s}\|D\Lambda_s\|_H\le C(\kappa)$. For $1<r<2$,
\begin{equation}\label{src:boundary-integral}
 \begin{aligned}
 \int_0^S\mathbf1_{\{R_s\le2\}}e^{-s}|C_sE_{S,s}|\|D\Lambda_s\|_H\,ds
 &\le C(\kappa)\int_r^2\frac{2R^3}{(R^2-1)^2}\,dR\\
 &=C(\kappa)\left(\log\frac3{r^2-1}
                   +\frac1{r^2-1}-\frac13\right).
 \end{aligned}
\end{equation}
When $R_s\ge2$, $|C_sE_{S,s}|\le32/3$ and the integrand in
\eqref{src:finite-derivative} is bounded by
$C(\kappa)e^{-s}(1+\sqrt s)$. Integration gives
\eqref{src:finite-uniform}, also for $r\ge2$, when only this last
part is needed.
\end{proof}

\subsection{Natural length and the weighted derivative}\label{app:weighted}

\begin{proof}[Proof of Lemma~\ref{src:lem:length}]
Translate the root to $0$ and fix $t<\ell_-$. On $\{t<\ell\}$ put
\[
 N_t=\liminf_{n\to\infty}n^{2-d}\int_{\mathbb C}
      \mathbf1_{\{\operatorname{dist}(z,K_t)<1/n\}}\,dA(z)
\]
and set $N_t=0$ after killing. This is $\mathcal F_t$-measurable by
Section~\ref{pre:prefixes}. On surviving prefixes the limit exists
almost surely by \cite[Definition~2.1 and Remark~2.2]{ZhanLoop}.
It equals $M_\Gamma(K_t)\le L$ on rooted loops and the elapsed natural
time under $\mathbb P_\gamma$.
By monotonicity of capacity and \eqref{pre:natural-small-tail},
\begin{align}
 e^t&\le\max_{0\le u\le N_t}|\gamma(u)|,\qquad \tau_{e^t}\le N_t,
                                      \label{src:prefix-length}\\
 \mathbb E_\gamma\tau_r^{-m}
 &=m\int_0^\infty u^{-m-1}\mathbb P_\gamma(\tau_r<u)\,du\notag\\
 &\le Cm\int_0^\infty u^{-m-1}
            e^{-c_*r^{d/(d-1)}u^{-1/(d-1)}}\,du
 =C_mr^{-dm},\quad r,m>0.\label{src:negative-exit}
\end{align}
For $\vartheta>0$, the stationary density of $X_t$ gives
\begin{equation}\label{src:h-moment}
 \mathbb E_\gamma h_\kappa(X_t)^\vartheta
 =Z_\kappa^{-1}\int_0^{2\pi}
   \sin(x/2)^{b+1-b\vartheta}\,dx<\infty
 \quad\Longleftrightarrow\quad b\vartheta<b+2.
\end{equation}
Choose $1<\vartheta<1+2/b$ and put
$\vartheta'=\vartheta/(\vartheta-1)$. The event $\{\ell\ge\ell_-\}$ is contained in
$\{t<\ell\}$, so translation and the prefix law
\eqref{src:prefix-density} give, for every $a$,
\begin{align}
 \int_{\{\ell\ge\ell_-\}}L^{-p}\,d\mu_a^1
 &\le \int_{\{t<\ell\}}N_t^{-p}\,d\mu_a^{1,\mathrm{or}}\notag\\
 &= A_\kappa e^{-\alpha t}\mathbb E_\gamma[h_\kappa(X_t)N_t^{-p}]\notag\\
 &\le A_\kappa e^{-\alpha t}
   (\mathbb E_\gamma h_\kappa(X_t)^\vartheta)^{1/\vartheta}
    (\mathbb E_\gamma\tau_{e^t}^{-p\vartheta'})^{1/\vartheta'}<\infty.
 \label{src:negative-length}
\end{align}
For the positive moment, $\operatorname{diam}\Gamma\le4e^\ell$ and
\eqref{pre:positive-length} give
\[
 \int_{\{\ell\le\ell_+\}}L\,d\mu_a^1
 \le\frac{2\pi}{2d-2}(4e^{\ell_+})^{2d-2}.
\]
Both bounds are uniform in $a$. Integrating over $|a|\le R$ and using
\eqref{src:unrooting} proves \eqref{src:weight-moments}.
\end{proof}

\begin{proof}[Proof of Lemma~\ref{src:weighted-cylinders}]
On $E$, $Q$ is finite by \eqref{src:weight-moments}. Products of
bounded measurable auxiliary functions supported in $E$ and smooth
bounded Wiener cylinders form an algebra generating the product
$\sigma$-field there, since $B_t=I_1(\mathbf1_{[0,t]})$.
The monotone class theorem and exhaustion by these sets give density
of $\mathcal C_{\rm src}$ in $L^2(Q)$.

Suppose $G_n\in\mathcal C_{\rm src}$ and
$(G_n,DG_n)\to(0,U)$ in $L^2(Q)\times L^2(Q;H)$. Then
\[
 \int_E(|G_n|+\|DG_n-U\|_H)\,dQ_0
 \le\left(\int_E L\,dQ_0\right)^{1/2}
   \big(\|G_n\|_{L^2(Q)}+\|DG_n-U\|_{L^2(Q;H)}\big)\longrightarrow0 .
\]
For $h\in H$ and $F=\mathbf1_E F_0$ with $F_0\in\mathcal C_{\rm src}$,
take $\chi\in C_c^\infty(\mathbb R)$ with $\chi(0)=1$ and put
$F_m=F\chi(I_1(h)/m)$. Gaussian integration by parts
\cite[Section~1.2]{Nualart} gives
\begin{equation}\label{src:weight-cancellation}
 \int F_m\langle U,h\rangle_H\,dQ_0
 =\lim_n\int G_n\big(I_1(h)F_m-\langle DF_m,h\rangle_H\big)\,dQ_0=0 ,
\end{equation}
since the factor multiplying $G_n$ is bounded and supported in $E$.
Let $m\to\infty$ by dominated convergence. The same generating algebra
and a countable dense set of $h$ give $U=0$ on $E$, hence $Q$-almost
everywhere by exhaustion. This proves closability.

The graph of $D$ in $L^4(\mathbb P)\times L^4(\mathbb P;H)$ is
separable and closed. Approximate the measurable sections of $(G,DG)$
by simple functions with smooth cylinder values in this graph. This gives
$G_n\in\mathcal C_{\rm src}$ supported in $E$ with
\[
 V_n=(G_n-G,DG_n-DG)\to0\quad\text{in }L^4(Q_0;\mathbb R\times H).
\]
By \eqref{src:weight-moments},
\[
 \|V_n\|_{L^2(Q)}^2
 \le\left(\int_E L^{-2}\,dQ_0\right)^{1/2}\|V_n\|_{L^4(Q_0)}^2
 \longrightarrow0 ,
\]
which gives \eqref{src:weighted-transfer}.

Finally choose $U_n\in\mathcal C_{\rm src}$ converging to $U$ in the
graph norm of $D_Q$ and $Q$-almost everywhere. The Wiener chain rule
and \eqref{src:weighted-transfer} give $D_Q\psi(U_n)=\psi'(U_n)DU_n$,
since both components are bounded and vanish off a set of the form $E$.
By the Lipschitz bound and dominated convergence,
\[
 \psi(U_n)\to\psi(U)\quad\text{in }L^2(Q),\qquad
 \psi'(U_n)DU_n\to\psi'(U)D_QU\quad\text{in }L^2(Q;H).
\]
Closedness of $D_Q$ proves the assertion.
\end{proof}

\section{Circular controls}\label{round:appendix}

\subsection{Entrance variations and mode controls}\label{app:circular-entrance}

\begin{proof}[Proof of Lemma~\ref{round:lem:differential}]
Fix $h\in H$ and use $B^\varepsilon$ in \eqref{intro:deterministic-variation},
omitting the superscript at zero. For $x,x'\in(0,\pi)$ let $Y^{x,\varepsilon}$
solve $\dot Y=\beta(Y)+\varepsilon\sqrt\kappa\,h$ from $x$, where
$\beta(y)=2\cot(y/2)$. Put $d_s=\min(\sqrt s,1)$. Up to the first
endpoint hit, $\beta'\le-1$ gives
\[
 \begin{aligned}
 |Y_s^{x,\varepsilon}-Y_s^{x,0}|
 &\le |\varepsilon|\sqrt\kappa\int_0^s e^{r-s}|h_r|\,dr
 \le |\varepsilon|\sqrt\kappa\,d_s\|h\|_H,\\
 |Y_s^{x,\varepsilon}-Y_s^{x',\varepsilon}|
 &\le e^{-s}|x-x'|.
 \end{aligned}
\]
Since $Y_s^{x,0}=2\arccos(e^{-s}\cos(x/2))\in[2\vartheta_s,\pi]$
and $\vartheta_s\ge c_*d_s$ for some $c_*>0$,
$|\varepsilon|\sqrt\kappa\|h\|_H<\min(c_*,\pi/2)$ implies
\[
 c_*d_s\le Y_s^{x,\varepsilon}\le3\pi/2,\qquad
 |\beta(Y_s^{x,\varepsilon})|\le C/d_s .
\]
Thus there is no hit. As $x\downarrow0$, the solutions converge
uniformly to $Y^\varepsilon$, which solves the entrance equation by
local integrability of $d_s^{-1}$. Put
$w_s^\varepsilon=Y_s^\varepsilon-Y_s$. Variation of constants gives
\[
 \frac{w_s^\varepsilon}{\varepsilon}
 =\sqrt\kappa\int_0^s h_r
  \exp\!\left(\int_r^s\!\int_0^1
        \beta'(Y_u+t w_u^\varepsilon)\,dt\,du\right)dr.
\]
The initial term at $r_0\downarrow0$ is bounded by
$\sqrt{\kappa r_0}\|h\|_H$. For $0<r<s$ the exponential is at most
$e^{r-s}$ and tends to
$\exp(-\int_r^s\csc^2\vartheta_u\,du)=\tan\vartheta_r/\tan\vartheta_s$.
Dominated convergence and \eqref{src:reverse-driver} yield
\eqref{round:linear-angle}--\eqref{round:linear-phase}, with
\[
 |\xi_s^\varepsilon-\xi_s|\le|\Lambda_s^\varepsilon-\Lambda_s|
 \le 2|\varepsilon|\sqrt{\kappa s}\,\|h\|_H.
\]

For $|z|=R>1$ put $Q_s^\varepsilon=(Z_s^\varepsilon-\xi_s^\varepsilon)
(Z_s-\xi_s)$ and $a_s^\varepsilon=-2\xi_s^\varepsilon\xi_s/Q_s^\varepsilon$.
Subtracting \eqref{src:reverse-ode} for the two paths gives
\[
 (\partial_s-a_s^\varepsilon)\big[e^{-s}(Z_s^\varepsilon-Z_s)\big]
 =2e^{-s}\frac{Z_s^\varepsilon Z_s}{Q_s^\varepsilon}
       (\xi_s^\varepsilon-\xi_s).
\]
By \eqref{src:radial-lower},
$|a_s^\varepsilon|\le 2e^{-s}/(R-1)^2$ and
$|Z_s^\varepsilon Z_s/Q_s^\varepsilon|\le R^2/(R-1)^2$.
The same equation gives $Z_s^\varepsilon\to Z_s$ for fixed $s$.
By \eqref{src:linear-coefficients} and $F_*'=1$,
\[
 \exp\!\left(\int_s^\infty a_u^\varepsilon\,du\right)
 \longrightarrow\lim_{S\to\infty}E_{S,s}
 =\lim_{S\to\infty} e^{s-S}Z_S'/Z_s'=e^s/Z_s'.
\]
After division by $\varepsilon$ the variation-of-constants integrand
is bounded by $C_R e^{-s}\sqrt s\,\|h\|_H$. Passing first to infinite
time, then to $\varepsilon=0$, uniformly on $|z|=R$, gives
\begin{equation}\label{round:flow-differential}
 D_0F_*(z)[h]=\int_0^\infty
 \frac{C_s(z)}{Z_s'(z)}\,\delta\Lambda_s[h]\,ds,\qquad
 |C_s(z)/Z_s'(z)|\le C_R e^{-s}.
\end{equation}
This proves the asserted bound.
\end{proof}

\begin{proof}[Proof of Lemma~\ref{round:lem:controls}]
Set $U_s=Z_s/Z_s'$. By \eqref{src:reverse-ode} and
\eqref{src:linear-coefficients},
\[
 i\,\partial_s U_s=i\frac{\dot Z_s-A_sZ_s}{Z_s'}=\frac{C_s}{Z_s'},
 \qquad \lim_{s\to\infty}U_s=F_*/F_*'=z-1.
\]
For $r>0$ put $x=\cot\vartheta_r$ and $y=\cot\vartheta_s$,
so $s(y)=\tfrac12\log(1+y^{-2})$. On $|z|=R>1$,
\eqref{round:flow-differential} gives
\[
 \int_0^\infty |\partial_sU_s|\int_0^s|h_r|\,dr\,ds
 \le C_R\int_0^\infty e^{-r}|h_r|\,dr\le C_R\|h\|_H.
\]
Fubini and integration by parts in \eqref{round:flow-differential} give
\[
 \begin{aligned}
 H_r(z)&=i\int_r^\infty\partial_sU_s(z)
          \left(\frac{3\cot\vartheta_s}{2x}-\frac12\right)ds\\
 &= i\left[-U_r(z)-\tfrac12(z-1)+\frac3{2x}\int_0^x U_{s(y)}(z)\,dy\right],\\
 D_0F_*(z)[h]&=\sqrt\kappa\int_0^\infty h_r H_r(z)\,dr .
 \end{aligned}
\]
With $E=E_s$, $\Delta=\Delta_s(z)$ and $s>0$, \eqref{round:arcinverse} gives
\[
 U_s=\frac{2\{(z-E)\Delta-\Delta^2\}}{(E-1)^2},\qquad
 \partial_z^3U_s=\frac{3(1-E^2)^2(z+E)}{4\Delta^5}.
\]
For $z=1+\rho$, $0<\rho<1$ and $s\ge r_0>0$,
\[
 |\Delta|\le\sqrt{\rho(2+\rho)},\qquad
 |E-1|\ge2\sin\vartheta_{r_0},\qquad
 |U_s(z)|+|H_s(z)|\le C_{r_0}\sqrt \rho .
\]
Thus $|D_0F_*(1+\rho)[h]|\le C_{r_0}\sqrt{\kappa\rho}\,\|h\|_1\to0$
for $h$ compactly supported in $[r_0,\infty)$.

For $|z|>1$, $U_{s(y)}$ extends locally uniformly to $y=0$, so
Cauchy's formula permits differentiation under the $y$-integral.
Since $y=i(E+1)/(E-1)$,
\[
 \frac{dE}{dy}=-\frac{(E-1)^2}{2i},\qquad
 \frac{d}{dy}\left(-\frac{i(E+1)^3(z-E^2)}{2\Delta^5}\right)
     =\partial_z^3 U_{s(y)}(z).
\]
The primitive vanishes at $y=0$ since $E\to-1$. Evaluating at
$x=i(E_r+1)/(E_r-1)$ gives
\[
 \begin{aligned}
 \partial_z^3H_r(z)
 &=i\left[-\partial_z^3U_r(z)
     -\frac{3i(E_r+1)^3(z-E_r^2)}{4x\Delta_r(z)^5}\right]\\
 &=6e^{5i\vartheta_r}\sin\vartheta_r\cos^2\vartheta_r
          \frac{z-1}{\Delta_r(z)^5}.
 \end{aligned}
\]
On $|z|>1$, the binomial series in \eqref{round:PN} gives
\[
 \frac{z-1}{\Delta_r(z)^5}
  =z^{-4}(1-z^{-1})^{-3/2}(1-E_r^2z^{-1})^{-5/2}
  =\sum_{m\ge2}p_{m-2}(E_r^2)z^{-m-2}.
\]
Comparing coefficients gives
\[
 -(m^3-m)[z^{1-m}]H_r
 =[z^{-m-2}]\partial_z^3H_r=\tfrac{3i}{2}T_m(r).
\]
The Fubini bound allows coefficient extraction on $|z|=R$ under the
$r$-integral, giving \eqref{round:mode-response}.
\end{proof}

\subsection{Orthogonality and completeness}

\begin{proof}[Proof of Lemma~\ref{round:lem:orthogonal}]
Write $H^2=H^2(\mathbb D)$ for the Hardy space, identified with
its boundary values in $L^2((0,2\pi),d\theta;\mathbb C)$.
Set $\theta=4\vartheta_s$, $z=e^{i\theta}$. Since
$ds=\tfrac14\tan(\theta/4)\,d\theta$, the map
\begin{equation}\label{round:Uunitary}
 (\mathcal Uh)(\theta)=\sqrt{\tfrac14\tan(\theta/4)}\,
                      h(-\log\cos(\theta/4))
\end{equation}
is unitary from $H$ onto $L^2((0,2\pi),d\theta;\mathbb R)$.
Use the same notation for its complexification. With the branch
positive at zero put $F(z)=(1-z)^{3/2}$. By \eqref{round:Tm},
\begin{equation}\label{round:UT}
 \mathcal UT_m=\tfrac14 e^{i\pi/4}e^{i\theta/2}F(z)p_{m-2}(z).
\end{equation}
Consequently $\int_0^\infty T_mT_n\,ds=0$, since
$z(1-z)^3p_{m-2}(z)p_{n-2}(z)$ has zero constant term. Write
$\langle\cdot,\cdot\rangle_w$ for the inner product with weight
$w(\theta)=\tfrac12\sin^3(\theta/2)$, linear in the first variable. Then
\begin{equation}\label{round:orthmeasure}
 \int_0^\infty T_m\overline{T_n}\,ds
 =\langle p_{m-2},p_{n-2}\rangle_w .
\end{equation}

For $I_j=\langle z^j,1\rangle_w$, integration of
$(\sin^4 x\,e^{i(2j+1)x})'$ over $[0,\pi]$ gives
\[
 (2j+5)I_{j+1}=(2j-3)I_j,\qquad
 I_j=\frac43\frac{(-3/2)_j}{(5/2)_j}\quad(j\ge0).
\]
Hence for $N\ge1$ the binomial series and \eqref{round:PN} give
\[
 \langle p_N,1\rangle_w
 =\tfrac43[t^N](1-t)^{-3/2}(1-t)^{3/2}=0.
\]
Let $p_k^*(z)=z^k\overline{p_k(z)}$ on $S^1$.
Comparing coefficients in \eqref{round:PN} gives
\[
 Np_N=(N+\tfrac32)zp_{N-1}+\tfrac32 p_{N-1}^* .
\]
For $1\le j<N$, induction gives
\[
 N\langle p_N,z^j\rangle_w
 =(N+\tfrac32)\langle p_{N-1},z^{j-1}\rangle_w
 +\tfrac32\overline{\langle p_{N-1},z^{N-1-j}\rangle_w}=0 .
\]
Thus $p_N\perp p_{N-1}^*$ and $|p_{N-1}^*|=|p_{N-1}|$ on $S^1$. Hence
\[
 N^2\|p_N\|_w^2
 =\big((N+\tfrac32)^2-\tfrac94\big)\|p_{N-1}\|_w^2,\qquad
 \|p_N\|_w^2=\tfrac43\frac{(4)_N}{N!}
 =\tfrac29(N+1)(N+2)(N+3).
\]
This proves \eqref{round:Tinner}.

For $0<r<1$ put $q_r(z)=(1-rz)^{-3/2}$. As $r\uparrow1$,
\[
 |1-rz|^2=(1-r)^2+r|1-z|^2,\qquad
 |Fq_r|\le r^{-3/4},\qquad Fq_r\to1\quad\text{a.e. and in }H^2.
\]
Taylor approximation puts $Fq_r$ in
$\overline{F\mathbb C[z]}^{H^2}$. This shift-invariant space
contains $1$, hence all polynomials. Since $\deg p_N=N$,
\[
 \overline{\operatorname{span}_{\mathbb C}\{\mathcal UT_m:m\ge2\}}^{L^2}
 =e^{i\theta/2}H^2,\qquad
 L^2((0,2\pi);\mathbb C)
 =e^{i\theta/2}H^2\oplus e^{-i\theta/2}\overline{H^2}.
\]
The second identity follows by multiplying the Fourier basis by
$e^{i\theta/2}$. If $h\in H$ is orthogonal to every $\operatorname{Re}T_m$
and $\operatorname{Im}T_m$, then $\mathcal Uh$ is real and orthogonal
to both summands. Hence $h=0$.
\end{proof}

\section{Conformal variations}\label{app:clock-proofs}

\subsection{Exterior coordinates}\label{app:collar-estimates}

\begin{proof}[Proof of Lemma~\ref{Bcollar:lem:terminal}]
Take $\chi\in C_c^\infty(U)$ equal to one near $K$.
For $h$ small put $F=\mathrm{id}+\chi h$, extended by the identity.
Cauchy's estimate gives
\[
 \|D_{\mathbb R}(\chi h)\|_\infty\le C_\chi\|h\|_\infty<1/2,\qquad
 \mu_F=\frac{h\,\bar\partial\chi}{1+h\,\partial\chi+\chi h'}.
\]
Thus $F$ is bi-Lipschitz and $h\mapsto\mu_F$ is holomorphic into
$L^\infty$. For a fixed $t\le\ell$ pull back by $f_t$ and reflect,
\[
 \nu(\zeta)=(\mu_F\circ f_t)(\zeta)
              \frac{\overline{f_t'(\zeta)}}{f_t'(\zeta)},\quad |\zeta|>1,
 \qquad
 \nu(\zeta)=\frac{\zeta^2}{\bar\zeta^2}\,
       \overline{\nu(1/\bar\zeta)},\quad 0<|\zeta|<1 .
\]
The map $h\mapsto\nu$ is real analytic. The coefficient vanishes
on a fixed annulus $A$ about $S^1$ and near zero and infinity.
Let $w^\nu$ solve the Beltrami equation fixing $0,1,\infty$.
Reflection and uniqueness give $w^\nu(1/\bar\zeta)=1/\overline{w^\nu(\zeta)}$.
For a large circle enclosing the support put
\[
 d_\nu=\frac1{2\pi i}\oint_{|z|=R}w^\nu(z)z^{-2}\,dz,\quad
 H_h=\frac{|d_\nu|}{d_\nu}w^\nu,\quad
 \widetilde f_h=F\circ f_t\circ H_h^{-1}.
\]
Then $\widetilde f_h$ is conformal with leading coefficient
$e^t/|d_\nu|$, so $H_h=g_t^T\circ T\circ f_t$ on the exterior collar.

For coefficients supported off an open set $V$ and
$V'\Subset V$ bounded, Ahlfors--Bers \cite[Theorems~6 and 11]{AhlforsBers}
and normal family compactness give, for $\|\omega\|_\infty\le1$,
$\omega|_V=0$ and $r<1-\|\nu\|_\infty$,
\[
 \|[\lambda^n]w^{\nu+\lambda\omega}\|_{H^\infty(V')}
 \le r^{-n}\sup_{|\lambda|=r}
       \|w^{\nu+\lambda\omega}\|_{H^\infty(V')}\le C_r r^{-n}.
\]
Local boundedness and holomorphy on complex lines give holomorphy in
$\nu$. Apply this on $A$ and near the large circle. Cauchy's formula
gives real analytic dependence of $H_h$ in $C^3(\overline{A'})$ for
$S^1\subset A'\Subset A$. At $t=\ell$ take $R_*>1$ in this collar
with $\chi=1$ near $K(R_*)$. The chain rule gives
\[
 I_{T\Gamma}(v_T)=\frac1{2\pi i}\oint_{|\zeta|=R_*}
     \frac{SH_h-S(T\circ f)}{(T\circ f)'}\,v(f)\,d\zeta .
\]
Both derivatives in the Schwarzian denominators stay bounded away
from zero on the contour. This proves real analyticity in $(h,v)$.

For $h=sv$ use a dot for $\partial_s|_0$. Differentiating
$\widetilde f_{sv}\circ H_{sv}=(\mathrm{id}+sv)\circ f_t$ gives
\[
 \dot H=\frac{v\circ f_t}{f_t'}-\frac{\dot{\widetilde f}}{f_t'},
 \qquad
 \frac{\dot{\widetilde f}(\zeta)}{f_t'(\zeta)}
      =b\zeta+O(1)\quad(\zeta\to\infty),\qquad b\in\mathbb R.
\]
Indeed, the Laurent coefficients can be differentiated on a fixed
circle in the collar by the analytic inverse function theorem, and the
leading coefficient is real. Since $\dot H(\zeta)/(i\zeta)$ is real
on $S^1$,
\[
 \widehat u_{v,t}(0)=\operatorname{Im}V_{v,t,1},\qquad
 \widehat u_{v,t}(m)=-iV_{v,t,m+1},\qquad
 \widehat u_{v,t}(-m)=\overline{\widehat u_{v,t}(m)}\quad(m\ge1).
\]
This is \eqref{resp:finiteFourier}.
\end{proof}

\begin{proof}[Proof of Lemma~\ref{Bcollar:lem:bounds}]
By monotonicity of the exterior Green functions,
\[
 0<\log|g(z)|\le\log|g_t(z)|\quad(z\notin K),\qquad
 f_t(RS^1)\subset K(R),\quad \bigcap_{R>1}K(R)=K .
\]
Write $f_t=a+e^t\widehat f_t$. Koebe's estimates applied to
$1/\widehat f_t(1/z)$ on $\mathbb D$ give
\[
 \max_{|\zeta|=R}\big(|\widehat f_t(\zeta)|
                  +|\widehat f_t'(\zeta)|^{-1}\big)\le C(R).
\]
At the root $a$ write $v(z)=v(a)+v'(a)(z-a)+(z-a)^2r_a(z)$.
With $\delta=\operatorname{dist}(K,\partial U)/3$, Cauchy's formula
on $|z-a|=2\delta$ and direct division for $|z-a|\ge\delta$ give
$\|r_a\|_\infty\le3\delta^{-2}\|v\|_\infty$.
The first two terms below have no powers of degree $j\ge2$,
\[
 \frac{v\circ f_t}{f_t'}
 =e^{-t}\frac{v(a)}{\widehat f_t'}+
      v'(a)\frac{\widehat f_t}{\widehat f_t'}+
      e^t\frac{\widehat f_t^2}{\widehat f_t'}(r_a\circ f_t).
\]
Cauchy's coefficient formula on $RS^1$ proves \eqref{collar:coefficient}.

Let $U_0\Subset U$ contain $K(R_0)$ with $\chi=1$ on $U_0$ and set
$K^s=T_s(K)$, $t_s=\ell_{T_s}(t)$. By the bi-Lipschitz bounds for
$\mathrm{id}+s\chi h$ and the transfinite diameter formula,
\[
 \tfrac12e^t\le e^{t_s}\le\tfrac32e^t,\qquad
 \operatorname{dist}(K^s,\partial T_s(U_0))
 \ge\tfrac12\operatorname{dist}(K,\partial U_0).
\]
For each $s_0$ choose $R>1$ so that the closed region bounded by
$f_{T_{s_0}\Gamma}(RS^1)$ lies in $T_{s_0}(U_0)$. Kernel convergence gives
\[
 f_{T_s\Gamma}\longrightarrow f_{T_{s_0}\Gamma}
 \quad\text{uniformly on }RS^1\quad(s\to s_0).
\]
The inclusion persists for nearby $s$ by the uniform bi-Lipschitz
bounds. Take the minimum radius from a finite cover of $[0,1]$.

With $v_s=h\circ T_s^{-1}$ and $u=u_{v_s,t_s}$ on the image traversal,
\[
 \|u'\|_\infty+\|\mathcal Pu\|_\infty
 \le 2\sum_{m\ge1}m^3|V_{v_s,t_s,m+1}|
 \le C_he^t\sum_{m\ge1}m^3R^{-m-1}.
\]
Since $T_{s+\varepsilon}\circ T_s^{-1}=\mathrm{id}+\varepsilon v_s$,
$\partial_s k_t^s=u\circ k_t^s$. The chain rule gives
\begin{equation}\label{collar:angular-derivatives}
 \partial_s\log(k_t^s)'=u'\circ k_t^s,\qquad
 \partial_sS_{\rm pr}(k_t^s)=((\mathcal Pu)\circ k_t^s)((k_t^s)')^2 .
\end{equation}
Integration from $k_t^0=\mathrm{id}$ gives
$\|(k_t^s)'\|_\infty\le\exp(C_he^\ell)$ and then
\eqref{collar:projective-decay}.
\end{proof}

\subsection{The drift and the circular controls}\label{app:drift}

\begin{proof}[Proof of Lemma~\ref{resp:lem:bridge}]
Put $k=k_t^{\mathrm{id}+\varepsilon v}$, $\lambda=\lambda_t$, $q=q_t$,
$X=\lambda-q\in(0,2\pi)$ and $\sigma=k'(\lambda)$.
The angular Loewner equation \cite[(3.9), (3.13)--(3.14)]{ZhanLoop} is
\[
 \partial_t k(x)=\sigma^2\cot\frac{k(x)-k(\lambda)}2
               -k'(x)\cot\frac{x-\lambda}2,\qquad
 (\partial_t k)(\lambda)=-3k''(\lambda).
\]
In the image clock $d\widehat t=\sigma^2dt$ define the transformed
driving increments by
$\sqrt\kappa\,d\widetilde W^-_{\widehat t}
 =d(k(\lambda))-r_\kappa\cot((k(\lambda)-k(q))/2)\,d\widehat t$.
It\^o's formula and \eqref{resp:killedlambda} give
\[
 \begin{aligned}
 d\widetilde W^-_{\widehat t}&=\sigma(dW_t^-+\theta_t^\varepsilon dt),\\
 \theta_t^\varepsilon&=\frac{r_\kappa}{\sqrt\kappa}
 \left(\cot\frac X2+\frac{k''(\lambda)}{\sigma}
      -\sigma\cot\frac{k(\lambda)-k(q)}2\right),\qquad
 \left.\partial_\varepsilon\theta_t^\varepsilon\right|_0=\theta_{v,t}.
 \end{aligned}
\]
Write $u=u_{v,t}$, $u_j^{\lambda}=u^{(j)}(\lambda)$, $u_j^q=u^{(j)}(q)$,
$U=u_0^{\lambda}-u_0^q$, $C=\cot(X/2)$ and $J=(1+C^2)/2$.
Linearizing in $\varepsilon$ and expanding at the tip gives
\[
 \begin{aligned}
 \partial_t u(x)&=(2u_1^{\lambda}-u'(x))\cot\frac{x-\lambda}2
                    -\frac{u(x)-u(\lambda)}{1-\cos(x-\lambda)},\\
 \partial_t u(\lambda+y)&=-3u_2^{\lambda}-\tfrac13(4u_3^{\lambda}+u_1^{\lambda})y+O(y^2).
 \end{aligned}
\]
Here $\partial_t$ acts at a fixed spatial argument. On compact time
intervals the prefixes lie in a common disk. Green function monotonicity
gives a common annulus where the reflected coefficients of
Appendix~\ref{app:collar-estimates} vanish. The Cauchy estimates there give
\[
 \sup_{t\in[t_1,t_2]}
 \big\|\varepsilon^{-1}(k_t^{\mathrm{id}+\varepsilon v}-\mathrm{id})
      -u_{v,t}\big\|_{C^3(S^1)}=O(|\varepsilon|),\qquad t_1<t_2<\ell .
\]
Thus we may differentiate the integrated angular equation off the tip.
For polynomial $v$, \eqref{resp:finiteFourier} is a finite sum with
differentiable coefficients, so the identity extends to the tip.

Up to exit from $(1/n,2\pi-1/n)$, apply It\^o's formula with
$dq=-C\,dt$ and $dX=\sqrt\kappa\,dW_t^-+(r_\kappa+1)C\,dt$,
\[
 \begin{aligned}
 dU&=\sqrt\kappa u_1^{\lambda}\,dW_t^-
       +[r_\kappa u_2^{\lambda}+(r_\kappa+2)u_1^{\lambda}C-UJ]\,dt,\\
 dC&=-\sqrt\kappa J\,dW_t^-+2JC\,dt,\qquad
 d[U,C]_t=-\kappa u_1^{\lambda}J\,dt,\\
 d(u_1^{\lambda}+u_1^q)&=\sqrt\kappa u_2^{\lambda}\,dW_t^-
 +\big[(\kappa/2-4/3)u_3^{\lambda}-u_1^{\lambda}/3+r_\kappa u_2^{\lambda} C-2u_1^{\lambda}J+UCJ\big]\,dt.
 \end{aligned}
\]
For $G_t=UC-u_1^{\lambda}-u_1^q$, the product rule gives
\begin{equation}\label{resp:itoG}
 \frac{r_\kappa}{\kappa}\,dG_t
 =-\theta_{v,t}\,dW_t^-+\frac{c_\kappa}{6}\mathcal Pu_{v,t}(\lambda_t)\,dt .
\end{equation}
Indeed $u_1^{\lambda}C-UJ-u_2^{\lambda}=-\mathcal B_Xu(\lambda)$ and
$r_\kappa(4/3-\kappa/2)/\kappa=c_\kappa/6$.

For $t<\ell\wedge\ell_+$, \eqref{resp:finiteFourier} gives
$\sum_{j=1}^3\|u^{(j)}\|_\infty\le C_{v,a,\ell_+}e^t$ uniformly.
To see this, write $f_t=a+e^t\widehat f_t$. For $m\ge1$,
\[
 V_{v,t,m+1}=\sum_{j=2}^{\deg v}
 e^{(j-1)t}\frac{v^{(j)}(a)}{j!}
 [\zeta^{m+1}]\frac{\widehat f_t^j}{\widehat f_t'} .
\]
The brackets are bounded by Koebe distortion on $|\zeta|=2$ and
vanish for $m+1>j$. With $\delta_t=\operatorname{dist}(X_t,2\pi\mathbb Z)$,
Taylor expansion at $\lambda_t$ gives
\[
 |G_t|\le Ce^t\delta_t^2,\qquad
 |\theta_{v,t}|\le Ce^t\delta_t,\qquad
 \|\mathcal Pu_{v,t}\|_\infty\le Ce^t.
\]
By Proposition~\ref{src:prop:source}, $\delta_t\to0$ at closing.
For $t_0<\ell_-$, set
\[
 \tau_n=\ell_+\wedge\inf\{t_0\le t<\ell:\delta_t\le1/n\}
 \uparrow\ell\wedge\ell_+ .
\]
The Burkholder--Davis--Gundy inequality gives
\[
 \mathbb E_{a,t_0}\left|\int_{\tau_n}^{\ell\wedge\ell_+}
     \theta_{v,t}\,dW_t^-\right|^p
 \le C_p\mathbb E_{a,t_0}\left(\int_{\tau_n}^{\ell\wedge\ell_+}e^{2t}dt\right)^{p/2}
 \longrightarrow0 .
\]
On $\{\ell_-\le\ell\le\ell_+\}$, $G_{\tau_n}\to0$ and
$|G_{t_0}|\le Ce^{t_0}$. Integrating \eqref{resp:itoG} yields
\[
 \left|\int_{t_0}^\ell\theta_{v,t}\,dW_t^-
 -\frac{c_\kappa}{6}\int_{-\infty}^\ell\mathcal Pu_{v,t}(\lambda_t)\,dt
 \right|\le C e^{t_0}.
\]
By \eqref{resp:killedlambda} the increments agree on survival to any
later start. Finiteness in \eqref{src:alive-mass} gives \eqref{resp:bridge-score}.

On the circular arcs, let $u$ again denote the field in \eqref{round:welding}.
By \eqref{resp:thetav}, \eqref{round:bridge-kernel} reduces to
\begin{equation}\label{round:prefix-control}
 \mathcal B_{2\vartheta_s}u_{v,-s}(3\vartheta_s)
          =\tfrac{\sqrt\kappa}{3}h_u(s).
\end{equation}
Fix $s>0$ and write $\vartheta=\vartheta_s$, $E=e^{2i\vartheta}$,
$\rho=\cos\vartheta$, $f=f_{-s}$ and $\xi=e^{3i\vartheta}$.
By \eqref{resp:Boperator}, for $j\ge0$,
\[
 \mathcal B_{2\vartheta}e^{ij\cdot}(3\vartheta)
   =\xi^j\beta_j,\qquad
 \beta_j=-j^2+
  \frac{1-E^{-j}-ij\sin(2\vartheta)}{1-\cos(2\vartheta)}.
\]
For $|\zeta|=R>1$ and sufficiently small $|r|>0$, set
\[
 R_r(\zeta)=\sum_{m\ge0}r^m\frac{f(\zeta)^{m+1}}{\zeta f'(\zeta)}
 =\frac{f(\zeta)}{\zeta f'(\zeta)(1-rf(\zeta))}.
\]
By univalence and \eqref{round:arcinverse}, $L=Z_s(1/r)$ is the
only pole of $R_r$ outside the contour. Since $R_r(\infty)=0$,
\[
 [\zeta^j]R_r=-\operatorname{Res}_{\zeta=L}
             \frac{R_r(\zeta)}{\zeta^{j+1}}
       =\frac{L^{-j}}{r^2L^2f'(L)^2}\qquad(j\ge0).
\]
Summing the geometric series and its derivatives gives
\[
 \sum_{j\ge0}\beta_j x^j
 =-\frac{2x^2(E-1)}{(x-E)(x-1)^3},\qquad |x|<1 .
\]
Put $\zeta_a=e^{i\vartheta}$. By \eqref{round:arcmap},
\[
 1-r=r \rho\frac{(L-\zeta_a)^2}{L-\rho E},
 \qquad 1-rE^2=r \rho\frac{(L-\xi)^2}{L-\rho E}.
\]
Using $f'(L)=\rho(L-\zeta_a)(L-\xi)/(L-\rho E)^2$ and
the square roots equal to one at $r=0$, we obtain
\[
 \begin{aligned}
 \frac{\sum_{j\ge0}\beta_j(\xi/L)^j}{r^2L^2 f'(L)^2}
 &=-\frac{2\xi^2(E-1)(L-\rho E)^4}
        {E\rho^2r^2(L-\zeta_a)^3(L-\xi)^5}\\
 &=\frac{-4ie^{5i\vartheta}\sin\vartheta\cos^2\vartheta\,r^2}
        {(1-r)^{3/2}(1-rE^2)^{5/2}}=\sum_{m\ge2}r^m T_m(s).
 \end{aligned}
\]
The series converges locally uniformly near $r=0$ since $L^{-1}=O(r)$.
As $\beta_0=\beta_1=0$, coefficient extraction in $r$ and
\eqref{resp:finiteFourier} give
\[
 \mathcal B_{2\vartheta}u_{v,-s}(3\vartheta)
 =2\operatorname{Im}\sum_{m\ge2}a_m T_m(s)
 =\frac{\sqrt\kappa}{3}h_u(s).
\]
\end{proof}

\end{document}